\documentclass[reqno,oneside]{amsart}
\usepackage{amssymb}
\usepackage{graphicx}
\usepackage[dvipsnames]{xcolor}
\usepackage[colorlinks=true,linkcolor=blue,
        citecolor=blue,urlcolor=blue]{hyperref}
\usepackage{mathrsfs}
\usepackage{enumitem}
\usepackage{bold-extra}
\usepackage{cases}

\usepackage[top=3cm, bottom=3cm, left=3cm, right=3cm, heightrounded,
 marginparwidth=2.5cm, marginparsep=3mm]{geometry}

\def\N{\mathbb{N}}
\def\Z{\mathbb{Z}}

\def\P{\mathbb{P}}
\def\E{\mathbb{E}}

\def\MM{\mathscr{M}}	
\def\II{\mathscr{I}}	
\def\PP{\mathscr{P}}

\def\RR{\mathscr{R}}

\def\CC{\mathfrak{C}}
\def\EE{\mathscr{E}}
\def\HH{\mathscr{H}}

\def\ZZ{\mathscr{Z}}

\def\Deg{\operatorname{Deg}}

\theoremstyle{plain}
\newtheorem{theorem}{Theorem}[section]
\newtheorem{lemma}[theorem]{Lemma}
\newtheorem{corollary}[theorem]{Corollary}
\newtheorem{proposition}[theorem]{Proposition}
\newtheorem{definition}[theorem]{Definition}

\numberwithin{equation}{section}

\usepackage{bm}

\newcommand{\mypara}[1]{%
 \medskip\noindent{\bfseries\scshape #1.}\quad }

\def\op{\bar p}
\def\oq{\bar q}
\newcommand{\1}{{\text{\Large $\mathfrak 1$}}}
\def\gG{\text{\textsf{\textbf{G}}}}	
\def\gX{\text{\textsf{\textbf{X}}}}	
\def\gY{\text{\textsf{\textbf{Y}}}}	
\def\gT{\text{\textsf{\textbf{T}}}}	
\def\VV{\mathscr V}

\def\DD{\mathscr D}

\def\gt{\text{\textsf{\textbf{t}}}}	

\newcommand{\define}[1]{{\em#1}}

\usepackage{tcolorbox}

\usepackage{graphicx}
\usepackage[margin=1cm]{caption}
\usepackage{subcaption}
\newcommand{\numero}[1]{ {\noindent \bf #1$^\text{o}$} }
\def\sA{\mathsf A}
\def\sB{\mathsf B}
\def\sD{\mathsf D}
\def\sQ{\mathsf Q}
\def\SS{\mathscr S}
\renewcommand{\phi}{\varphi}

\def\hh{\mathrm h}
\def\B{\mathbb B}
\def\bb{\mathrm b}

\usepackage{longtable}

\usepackage{datetime2}\DTMshowsecondsfalse\DTMshowzonefalse 

\begin{document}

\title[Common subhypergraphs of random hypergraphs]{
The largest common induced
subhypergraph of two random hypergraphs with possibly different parameters}
\author{Dimitris Diamantidis}
\thanks{D. Diamantidis, Dept. of Math., Univ. of Liverpool, UK}
\address{Department of Mathematical Sciences, University of Liverpool, Liverpool, UK}
\email{dimitris.diamantidis@liverpool.ac.uk}
\author{Takis Konstantopoulos}
\thanks{T. Konstantopoulos, Dept. of Math., Univ. of Liverpool, UK and
IACM-FORTH, Greece} 
\address{Department of Mathematical Sciences, University of Liverpool, Liverpool, UK
and Institute of Applied and Computational Mathematics, Foundation for
Research and Technology -- Hellas (FORTH), Heraklion, Crete, Greece}
\email{takiskonst@gmail.com}
\date{5 December 2026}

\begin{abstract}
We study the largest common induced subhypergraph of two independent random
$h$-uniform hypergraphs on $n$ vertices, with edge probabilities $p$ and $q$
in an open region containing the diagonal. For $h \ge 3$, we prove a sharp
two-point concentration result: the size of the largest common induced
subhypergraph is concentrated, with probability tending to $1$, on one of two
consecutive integers near $(2\lambda h!\log n)^{1/(h-1)}$, where $\lambda$ is
an explicit function of $p$ and $q$. The threshold is determined by an explicit
threshold function, and the concentration window has width $C_n/\log n$, where
$C_n \to \infty$ arbitrarily slowly with $C_n = o(\log n)$.
\end{abstract}



\maketitle

\hypersetup{linkcolor=Brown}
\setcounter{tocdepth}{1}
\tableofcontents

\section{\bfseries\scshape  Introduction}
Hypergraphs provide a natural framework for representing multi-way
interactions: a hyperedge encodes a relation among an arbitrary number of
vertices, and this allows one to model higher-order dependencies that cannot
be faithfully reduced to pairwise relations. Such interactions arise
naturally in theoretical computer science, for example in constraint
satisfaction problems and conjunctive queries \cite{F1983,M2013}; in these
cases the variables form the vertices of a hypergraph and the constraints
are subsets of variables that can be considered as hyperedges.  Another area
where hypergraphs appear naturally is that of relational databases
\cite{F1983}.  Hypergraphs also find increasing application in neural
networks \cite{Feng2019,AI2021} and in higher-order network data models
\cite{GZCN09}.

Given a set $V$ of size $n$, an integer $h \ge 2$, and $p \in (0,1)$, the
random $h$-hypergraph {\sc Bernoulli}$(n,p,h)$ includes each $h$-subset of
$V$ independently with probability $p$. For $h = 2$ this is the
Erd\H{o}s--R\'enyi graph $G(n,p)$.  Random hypergraphs form a well-studied
extension of random graph theory, with analogs of classical phenomena such
as the emergence of a giant component \cite{SPS85,KL2002}, coloring
\cite{DFG2015}, Hamiltonicity \cite{DF2011}, and isomorphism
\cite{CFHH2021}.

The problem studied here is the following. Let $X, Y$ be two independent 
Bernoulli $h$-hypergraphs with parameters $p, q$, respectively, and
let $M_n$ be the size of their largest common induced subhypergraph. What is
the asymptotic behavior of $M_n$?

The question originates with Chatterjee and Diaconis \cite{ChD23} who
observed a sharp contrast between the finite and infinite settings.  Indeed,
up to isomorphism, all nontrivial ($0<p<1$) Erd\H{o}s--R\'enyi graphs on a
countably infinite set, say the integers $\Z$, are the same.  Moreover, they
are all isomorphic to a deterministic graph known as the Rado graph
\cite{ER63,R64,CAM97,CAM01}.  However, the probability that any two
independent Erd\H{o}s-R\'enyi graphs on $n$ vertices
tends to $0$ fast as $n \to \infty$.  Chatterjee and Diaconis
proposed $M_n$ as a quantitative measure of this discrepancy and proved a
sharp phase transition for the case $p = q = 1/2$, showing that $M_n$ is
concentrated on two consecutive values with probability tending to $1$,
while leaving the same question for general $p$ and $q$ as an open problem. 
This problem was resolved by Surya, Warnke, and Zhu \cite{SWZ2025}
for the case of random graphs ($h=2$) and without restrictions on 
$p$ and $q$.
The proof of this extension is by far nontrivial.
Lenoir \cite{L2024} extended the question to a different direction,
namely to two independent random hypergraphs with 
laws {\sc Bernoulli}$(n_1,1/2,h)$ and {\sc Bernoulli}$(n_2,1/2,h)$.
We note that the {\sc Bernoulli}$(n,1/2,h)$ law is uniform among all
sets of vertices of size $h$.

Departing from uniformity,
in this paper we prove a sharp two-point concentration result for $X \sim
\text{\sc Bernoulli}(n,p,h)$ and $Y \sim \text{\sc Bernoulli}(n,q,h)$, for
$h \ge 3$ and $(p,q)$ restricted to lie in an open subset of $(0,1)^2$
containing the diagonal, defined by \eqref{BA}, a condition
that is rather technical and has to do with the proof techniques
more than anything else.
It is shown that, for $n$ large, the function $x \mapsto P(M_n > x)$ 
approaches a function that looks like a step function that is approximately
$1$ for $x$ slightly below a threshold size $m_*(n)$ and
approximately $0$ for $x$ slightly above it.
It is shown that $m_*(n)$ is of order $\Theta((\log n)^{1/(h-1)})$
(with constants depending on $p$ and $q$).
The concentration window over which there is a rapid change of
the function $x \mapsto P(M_n > x)$ 
has width $C_n/\log n$, where $C_n \to \infty$ as slowly as we wish and
such that $C_n = o(\log n)$.
Compared to Lenoir \cite{L2024}, we allow more general $p,q$ rather
than $p = q = 1/2$. The case $h = 2$ with unrestricted $p,q$ was treated in
Surya, Warnke, and Zhu \cite{SWZ2025}. 
Our argument uses $h \ge 3$ in an essential way, albeit in the 
last part of the proof.

The proof uses the first and second moment methods. The main technical
difficulty is controlling correlations between overlapping candidate
isomorphisms; we handle this by associating to each pair of candidate
isomorphisms a bipartite dependency graph whose connected components encode
the equalities forced among the edge-indicator random variables.
The combinatorial part of the argument includes a family of balance
identities for this dependency graph and explicit counts for certain classes
of pairs of $m$-matchings
(matchings between two sets of vertices each of size $m$). 
The combinatorial part may be of independent interest.

The paper is organized as follows.
We define some notions regarding hypergraphs and their isomorphisms,
followed by a short description of the probabilistic model
in Sections \ref{hypdefs} and \ref{probmodel}.
Section \ref{thresholdsec} defines a continuous strictly increasing
threshold function $W$ explicitly,
as the sum of a polynomial term and two slowly varying terms,
as well as the threshold size $m_*(n)$, introduced
implicitly via the inverse function $W^{-1}$,
at which the phase transition occurs.
Although an explicit formula for $m_*(n)$ does not exist,
the approximation of equation \eqref{m*second} 
in Appendix \ref{secappA} is remarkably accurate. The same appendix
also contains 
those analytical properties of $W$ and $m_*$ needed in proofs.

The main result, stated as Theorem \ref{thm2},
deals with the behavior of the function
$x \mapsto \P(M_n>x)$ outlined above.  
Section \ref{secub} states and proves the much easier phase transition for
the expectation of $N_m$, the number of isomorphisms between the two sets
of vertices of common size $m$ of the two random hypergraphs;
besides being interesting in its own right, it
is precisely this result that explains and defines the form of 
threshold function $W$ and threshold size $m_*$, so the reader is advised
not to omit it. 

Section \ref{upperboundsec} is a short proof of the upper bound,
that is, the behavior of $\P(M_n \ge x)$ for $x$ ``slightly above'' $m_*(n)$.
In Sections \ref{seclb}--\ref{setsofpairs} we develop the combinatorial
machinery for the lower bound. 
We rewrite $N_m^2$ as a sum of products of
independent random variables by introducing an equivalence relation on the
relevant vertex sets; we then encode this equivalence relation by a
deterministic ``dependency graph'' for each pair $(f,g)$ of $m$-matchings,
study its balance identities in Section~\ref{balidsec}, and compute the
sizes of certain classes of pairs of $m$-matchings in
Section~\ref{setsofpairs}.
Finally, the lower bound, namely the behavior of $\P(M_n \ge x)$ for small $x$,
is proved in Section \ref{lowerboundfinale} by using the balance identities
of Section \ref{balidsec} and the size computations of Section \ref{setsofpairs}.
Since the paper contains many symbols and notations, the reader may
find the short glossary of Section \ref{notationindex} useful.

\section{\bfseries\scshape Hypergraph-theoretic definitions}
\label{hypdefs}
We first give a brief description of all notions used in this paper. Most
of them are standard. The non-standard ones are those of an $m$-matching
(Definition \ref{mmatch}) and an $m$-isomorphism (Definition \ref{miso}).

For a set $V$, we denote by $\PP(V)$ its power set and, for $h \ge 1$, by
$V^{(h)}$ the set of all $h$-subsets of $V$; thus $|V^{(h)}| = \binom{|V|}{h}$.

A hypergraph $\gG=(V,E)$ is a set $V$ together with a collection $E$ of subsets
of $V$. The elements of $V$ are called vertices and the elements of $E$
hyperedges. The size\footnote{
The terminology may not be standard: sometimes, the word ``size'' 
refers to the cardinality of $E$.
}
of $\gG$ is the cardinality of $V$.

Let $(V_1,E_1)$, $(V_2,E_2)$ be hypergraphs and $f: V_1 \to V_2$ a function.
For $e \subset V_1$, let
\begin{equation} 
f(e):=\{f(v):v\in e\}.
\label{fext}
\end{equation}
We denote by $f$ both the original map $V_1 \to V_2$ and its extension to 
$\PP(V_1) \to \PP(V_2)$.
We say that $f$ is an \define{isomorphism} between $(V_1,E_1)$ and $(V_2,E_2)$
if $f: V_1\to V_2$ is a bijection such that, for all $e$,
\begin{equation} 
\label{whatisiso}
e\in E_1 \iff f(e)\in E_2.
\end{equation}
We write $(V_1,E_1) \stackrel{f}{\cong} (V_2,E_2)$ to denote that $f$ is
an isomorphism. We say that the two hypergraphs are isomorphic,
and write $(V_1,E_1) \cong (V_2,E_2)$, if
$(V_1,E_1) \stackrel{f}{\cong} (V_2,E_2)$ for some $f$.

Let $\gG=(V,E)$ be a hypergraph and let $A \subset V$.  The \define{induced
subhypergraph} of $\gG$ on $A$, denoted $\gG[A]$, is defined as 
\[
\gG[A] := \bigl(A, E[A]\bigr),
\]
where
\begin{equation*} 
E[A] := \{e \in E : e \subset A \}.
\end{equation*}

When $G_1=(V_1,E_1), G_2=(V_2, E_2)$ are two hypergraphs we are interested in
the \define{size of the largest common induced subhypergraph}, being the
integer defined by
\[
M(\gG_1, \gG_2) := \max \{m \in \Z_+:\, 
\exists A_1 \subset V_1 ~
\exists A_2 \subset V_2 \quad
|A_1|=|A_2|=m,\, \gG_1[A_1] \cong \gG_2[A_2]\},
\]
where $\Z_+ = \{0,1,2,\ldots\}$.

Some further terminology.

\begin{definition}[$m$-matching]
\label{mmatch}
An \define{$m$-matching} between sets $V_1, V_2$ is a bijection $f: A_1 \to A_2$, where $A_i \subset V_i$, $|A_i|=m$, $i=1,2$. We denote by $D_f$ and $R_f$ the domain and range of $f$, respectively, and by
\begin{equation*} 
\MM_m(V_1, V_2) = \text{ set of all $m$-matchings between $V_1$ and $V_2$}
\end{equation*}
the set of all such $m$-matchings.
\end{definition}

The size of $\MM_m(V_1,V_2)$ is computed by first selecting two size-$m$ subsets
of $V_1$ and $V_2$ and then a bijection between the selected sets:
\begin{equation} 
\label{Mmsize}
|\MM_m(V_1,V_2)| = \binom{n_1}{m} \binom{n_2}{m} m!,
\end{equation}
where $n_i = |V_i|$, $i=1,2$.

\begin{definition}[$m$-isomorphism]
\label{miso}
An \define{$m$-isomorphism} between hypergraphs $\gG_1=(V_1,E_1)$
and $\gG_2=(V_2,E_2)$
is an $m$-matching $f$ between $V_1, V_2$
such that $f$ is an isomorphism between $\gG_1[D_f]$ and $\gG_2[R_f]$. 
\end{definition}

We let
\begin{equation} 
\label{Imdef}
\II_m(\gG_1, \gG_2)  = 
\{f \in \MM_m(V_1, V_2):\, \gG_1[D_f] \stackrel{f}{\cong} \gG_2[R_f]\}.
\end{equation}
Hence
\[
M(\gG_1,\gG_2) = \max\{m \in \Z_+:\, \II_m(\gG_1,\gG_2) \neq \varnothing\}.
\]
Since an $m'$-isomorphism restricts to an $m$-isomorphism for $m \le m'$,
we have
\begin{equation*} 
M(\gG_1,\gG_2) \ge m \iff |\II_m(\gG_1, \gG_2)| \ge 1.
\end{equation*}

\section{\bfseries\scshape  The probabilistic model}
\label{probmodel}
With $U$ a finite set of size $n$, we let $U^{(h)}$ denote the set of 
its subsets of size $h$,
\[
U^{(h)} = \{A \subset U:\, |A|=h\},
\]
and let
\[
\gX=(X_e,\, e \in U^{(h)})
\]                                                                              
be a collection of i.i.d.\ {\sc Bernoulli}$(p)$ random variables:
\[
\P(X_e=1)=1-\P(X_e=0)=p.
\]
Also define the collection $E_\gX$ of subsets of $U$ by
\begin{equation} 
\label{Ex}
E_\gX := \{e \in U^{(h)}: X_e=1\}.
\end{equation}
We then define the {\sc Bernoulli}$(U,p,h)$ random hypergraph
to be the random hypergraph\footnote{
Note that in hypergraph research, the term $h$-uniform means that every
hyperedge has size $h$. Since we are interested in random hypergraphs, the
word ``uniform'' may be mistaken with the uniform distribution
on the set $V^{(h)}$ which is only a special case of our model, and it 
corresponds to $p=1/2$. In this case, and only this case, 
{\sc Bernoulli}$(U,1/2,h)$ assigns probability $2^{-\binom{n}{h}}$
to every subset of $U^{(h)}$.
}
\[
\gG_\gX=(U, E_\gX).
\]
Note that $\gG_\gX$ uniquely defines $\gX$,
so any function of $\gX$ is a function of $\gG_\gX$.

We also write \define{\sc Bernoulli$(n,p,h)$} if $U$ has size $n$.
We will also consider an independent {\sc Bernoulli}$(n,q,h)$ random hypergraph
$\gY$ on a vertex set $V$ of size $n$.
We assume that both $p$ and $q$ are strictly between $0$ and $1$.
Our goal is to study asymptotics for the quantity 
\[
M_n = M(\gG_\gX,\gG_\gY).
\]

\section{\bfseries\scshape  The threshold function and the phase transition
theorem} 
\label{thresholdsec}
Define the function $W: [h,\infty) \to [W(h),\infty)$ by\footnote{
$(x)_k := x(x-1)\cdots(x-k+1)$
}
\begin{equation} 
\label{newW}
W (x) = \frac{(x-1)_{h-1}}{\lambda h!} + \log x +
\frac{\log (2 \pi x)}{2x} , \quad x \ge h,
\end{equation}
and refer to it as the \define{threshold function}.
This function is parametrized by $\lambda>0$ and $h \in \{2,3,\ldots\}$.
See remarks at the end of this section that explain how this function arises.
We show in the appendix (Section \ref{secappA}) 
that $W$ is strictly increasing, something
that allows us to uniquely define $m_*(y)$ via
\begin{equation} 
\label{newm*}
W (m_*(y)) = 2 \log y + 1, 
\end{equation}
on an interval $y_0 \le y < \infty$, where the value of $y_0$, specified in
Section \ref{secappA}, is not relevant for our theorem below.  We refer to
$m_*(y)$ as the \define{threshold size} because the phase transition occurs
around the point $m_*(n)$, where $n$ is the size of the two random hypergraphs, in
the sense that, with probability tending to $1$,
$M_n$ is roughly $m_*(n)$ as $n \to \infty$.
This is made precise in Theorem \ref{thm2}.
The order\footnote{
The notation $a_n = \Theta(b_n)$ stands for $a_n=O(b_n)$ and $b_n = O(a_n)$,
namely $c_1 |b_n| \le |a_n| \le c_2 |b_n|$ for all large $n$, for
universal positive constants $c_1, c_2$.
} 
of the threshold size is
\begin{equation*} 
m_* (n)=\Theta\left((\log n)^{\frac{1}{h-1}}\right).
\end{equation*}

The parameter $\lambda$ of the threshold function is taken to be
\begin{equation} 
\label{newlambda} 
\lambda = - \big(\log[pq+(1-p)(1-q)]\big)^{-1},
\end{equation}
while $h$ is simply the edge size of the hypergraphs ($h=2$ for standard
graphs).

Throughout the paper, we set, for brevity,
\[
\op=1-p, \quad \oq=1-q.
\]
The parameters $p,q$ will be restricted, for technical reasons,
to the region
defined by the inequalities
\begin{equation} 
\label{BA}
\begin{aligned}
(pq+\op\oq)^3 &> (pq^2+\op\oq^2)^2,
\\
(pq+\op\oq)^3 &> (p^2q+\op^2\oq)^2 .
\end{aligned}  
\end{equation}
Note that the set of parameters $(p,q)$ for which these inequalities
hold is an open set that includes all points of the form $(p,p)$.

We now state our main theorem.

\begin{theorem}[Phase transition for the largest common subhypergraph]
\label{thm2}   
Let $\gG_\gX, \gG_\gY$ be independent random hypergraphs distributed as
{\sc Bernoulli}$(n,p,h)$ and {\sc Bernoulli}$(n,q,h)$, respectively, with
$h \ge 3$ and $(p,q)$ satisfying \eqref{BA}.  
Let 
\begin{equation*} 
M_n=M(\gG_\gX,\gG_\gY) = \text{ size of the largest common induced subhypergraph}.
\end{equation*}
Then there are integer sequences $m_-(n), m_+(n)$ with
\[
m_+(n)-m_-(n)\in \{1,2\}, \text{ for all large $n$},
\]
such that, as $n \to \infty$,
\begin{align}
&\P(M_n \ge m_-(n)) \to 1,	\label{I}  
\\
&\P(M_n \ge m_+(n)) \to 0.	\label{II}  
\end{align}
The sequences $m_{\pm}(n)$ are given by
\begin{equation} 
\begin{aligned}
m_-(n) &= \lfloor m_*(n) - C_n/\log n\rfloor,
\\
m_+(n) &= \lceil m_*(n) + C_n/\log n\rceil,
\end{aligned}
\label{m+-}
\end{equation}
where $m_*(n)$ is given by \eqref{newW}-\eqref{newm*} and
where $C_n$ is any sequence of positive real numbers such that
\begin{align*}
& C_n \to \infty, \\
& C_n/\log n \to 0.
\end{align*}
\end{theorem}

\mypara{Remarks on the theorem}
The fact that there is a gap between $m_-(n)$ and $m_+(n)$ is an artifact of
rounding: the gap is either $1$ or $2$ for all large $n$. This is often
referred to as a \define{two-point concentration phenomenon}. Two-point
concentration has been established for several classical parameters of random
graphs: the clique number \cite{Matula1972}, the chromatic number for
$p=n^{-1/2-\delta}$ with $\delta>0$ \cite{AlonKrivelevich1997}, the
independence number for $p>n^{-2/3+\epsilon}$ with $\epsilon>0$
\cite{BohmanHofstad2024}, and the domination number
\cite{GlebovLiebenauSzabo2015}. It has also been established for the chromatic
number of random $d$-regular graphs for $d=o(n^{1/5})$
\cite{BenShimonKrivelevich2009}, for the clique and chromatic numbers of random
geometric graphs \cite{Muller2008}, and for the chromatic number of sparse
random graphs \cite{AchlioptasNaor2005}; see \cite{L2024} for further
references. Our Theorem \ref{thm2} establishes the analogous phenomenon for
the largest common induced subhypergraph.

The slower the $C_n$ converges to infinity, the better the theorem
is in the sense that the set
\[
\{n \in \N:\, m_+(n)-m_-(n)>1\}
\]
becomes smaller.
Note, however, that $C_n$ cannot be taken to be zero or be a bounded sequence;
the theorem will not work in this case: the convergence in 
\eqref{I}--\eqref{II} may fail.

We establish the theorem in two steps. First, in Section~\ref{secub}, we prove
that $\P(M_n \ge m_+(n)) \to 0$, via an exact formula for the expected size
$\E|\II_m(\gG_\gX, \gG_\gY)|$ of the set of $m$-isomorphisms, evaluated at
$m = m_+(n)$. Second, in the remainder of the paper, we prove that
$\P(M_n \ge m_-(n)) \to 1$. This is done by the second moment method, which
requires estimating correlations between overlapping candidate isomorphisms
via further combinatorial and probabilistic arguments.

\mypara{Remarks on the threshold function}
To understand the appearance of the threshold function and size we
refer the reader to the proof of Theorem \ref{exp-phtr} below
regarding the expected number 
$\E N_m = \E|\II_m(\gG_\gX, \gG_\gY)|$ of $m$-isomorphisms between
$\gG_\gX$ and $\gG_\gY$.
The key calculation is that of $\log \E N_m$ in \eqref{Same}
where both $W$ and $m_*$ appear naturally.

Theorem \ref{exp-phtr} also gives an interpretation of
the sequence $C_n$: see \eqref{41} and \eqref{42} in the theorem
statement.

A precise second-order expansion of the threshold size is given in
\eqref{m*second}.

\section{\bfseries\scshape Phase transition for the expected number of
isomorphisms}
\label{secub}
We will first prove a phase transition theorem for the expectation of
\[
N_m = |\II_m(\gG_\gX,\gG_\gY)| ,
\]
the number of $m$-isomorphisms between the two random hypergraphs;
see Theorem \ref{exp-phtr} below.

Denote by $U$ and $V$ the vertex sets of the random hypergraphs $\gG_\gX,
\gG_\gY$, both of size $n$. Without loss of generality,
we assume that 
\[
U \cap V = \varnothing.
\]
Equivalently, let there be two independent collections of
independent random variables,
$\gX=(X_e,\, e \in U^{(h)})$, $\gY=(Y_e,\, e \in V^{(h)})$, where the $X_e$
are i.i.d.\ {\sc Bernoulli}$(p)$ and the $Y_e$ are  i.i.d.\ {\sc Bernoulli}$(q)$.
Assume $|U|=|V|=n$.  
As in \eqref{Ex}, the two random sets of hyperedges are
\[
E_\gX = \{e \in U^{(h)}: X_e=1\}, \quad
E_\gY = \{e \in V^{(h)}: Y_e=1\}.
\]

\begin{lemma}
\label{frei}
Let $f$ be an $m$-matching between $U$ and $V$. Then
\[
\gG_\gX[D_f] \stackrel{f}{\cong} \gG_\gY[R_f]
\iff X_e = Y_{f(e)} \text{ for all } e \in D_f^{(h)},
\]
and
\[
\P\big(\gG_\gX[D_f] \stackrel{f}{\cong} \gG_\gY[R_f]\big)
= (pq + \op\oq)^{\binom{m}{h}}.
\]
\end{lemma}
\begin{proof}
By \eqref{whatisiso}, $\gG_\gX[D_f] \stackrel{f}{\cong} \gG_\gY[R_f]$ is
equivalent to
\[
E_\gY[R_f] = \{f(e):\, e \in E_\gX[D_f]\}
\]
and this is further equivalent to
\[
\forall e \in D_f^{(h)}~ X_e=1 \iff Y_{f(e)}=1.
\]
Since the random variables are $\{0,1\}$--valued, this is 
equivalent to
\[
\forall e \in D_f^{(h)}~ X_e=Y_{f(e)}.
\]
But $\P(X_e=Y_{f(e)})= pq+\op\oq$, by the independence between $\gX$ and $\gY$.
Using the fact that the collection $\gX$ is i.i.d.\
and so is the collection $\gY$, and noting that $|D_f^{(h)}|$ has size $\binom{m}{h}$,
we obtain the second formula as well.
\end{proof}

\begin{lemma}
\begin{equation} 
\E N_m 
= |\MM_m(U,V)|^2\, e^{-\frac{1}{\lambda} \binom{m}{h}} 
= \binom{n}{m}\binom{n}{m} m!\, e^{-\frac{1}{\lambda} \binom{m}{h}}.
\label{ENm}
\end{equation}
\end{lemma}
\begin{proof}
By the definition \eqref{Imdef} of $\II_m(\gG_\gX, \gG_\gY)$
and the first assertion of Lemma \ref{frei},
\begin{equation} 
\label{Nm}
N_m 
= \sum_{f \in \MM_m(U,V)} \prod_{e \in D_f^{(h)}} \1_{X_e= Y_{f(e)}}.
\end{equation}
Taking expectation of both sides, using \eqref{Mmsize} for the size of
$\MM_m(U,V)$ and Lemma \ref{frei}, we obtain
\[
\begin{aligned}
\E N_m &= \sum_{f \in \MM_m(U,V)}  \P(X_e=Y_{f(e)}, \text{ for all } e \in D_f^{(h)})
\\
& = \sum_{f \in \MM_m(U,V)}  (pq+\op\oq)^{\binom{m}{h}} 
\\
&= |\MM_m(U,V)| \, (pq+\op\oq)^{\binom{m}{h}} 
\\
&= \binom{n}{m} \binom{n}{m} m! \, e^{-\frac{1}{\lambda}\binom{m}{h}},
\end{aligned}
\]
where we used $pq+\op\oq =e^{-1/\lambda}$, coming directly from
the definition \eqref{newlambda}.
\end{proof}

\begin{theorem}[Phase transition for the expected number of isomorphisms]
\label{exp-phtr}
Let $N_m$ be the expected number of $m$-isomorphisms between
$\gG_\gX$ and $\gG_\gY$. Let $C_n$ be a positive sequence such that
\[
\frac{C_n}{\log n} \to 0 \text{ and } C_n \to \infty,
\]
and let
\[
\begin{aligned}
m_-(n) &= \lfloor m_*(n) - C_n/\log n\rfloor,
\\
m_+(n) &= \lceil m_*(n) + C_n/\log n\rceil.
\end{aligned}                                                                   
\]
Then, as $n \to \infty$,
\begin{align}
\E N_{m_+(n)} & \le e^{-\Theta(C_n)}
\label{41}
\\
\E N_{m_-(n)} & \ge e^{\Theta(C_n)}
\label{42}
\end{align}
\end{theorem}
\begin{proof}
Rewrite \eqref{ENm} as
\[
\E N_m 
= e^{-\frac{1}{\lambda} \binom{m}{h}}\,
\frac{(n)_m (n)_m}{m!}.
\]
Define $\xi_1(m)$ and $\xi_2(n,m)$ via
\[
\begin{aligned}
m! &= m^m e^{-m} \sqrt{2\pi m} \, e^{\xi_1(m)},
\\
(n)_m &= n^m e^{-\xi_2(n,m)},
\end{aligned}
\]
let $\xi(n,m) = \xi_1(m) + 2 \xi_2(n,m)$
and substitute into the logarithm of \eqref{ENm} to obtain
\begin{align}
\log \E N_m 
&= - \frac{1}{\lambda} \binom{m}{h} - \log m! + 2 \log (n)_m 
\nonumber
\\
&=-\left[\frac{1}{\lambda} \binom{m}{h} +m \log m +\frac12 \log(2\pi m) \right]
+ \big[2m \log n + m\big] -\xi(n,m) 
\label{SamePrev}
\\
&= - m W(m) + m W(m_*(n)) -\xi(n,m).
\label{Same}
\end{align}  
The last line was obtained simply by using the definition \eqref{newW}
of $W$, which makes the first bracket in \eqref{SamePrev} be equal to
$mW(m)$, and the definition of $m_*$ via \eqref{newm*} which makes 
second bracket, $m(2\log n+1)$ equal to $W(m_*(n))$.

By Stirling's theorem we have that $\xi_1(m_\pm(n))\to 0$. 
On the other hand, since $m_\pm(n) = \Theta\bigl((\log n)^{\frac{1}{h-1}}\bigr)
= o(\sqrt{n})$, we also obtain (using a Taylor expansion for $\log(1-x)$) that
$\xi_2(n, m_\pm(n)) \to 0$ as well.
Hence, as $n \to \infty$, 
\[
\xi(n,m_\pm(n))=o(1).
\]

In \eqref{newWprime} we see that 
$W'(x) \ge \frac{1}{\lambda h} \binom{x-2}{h-2}$ 
and this implies
\begin{equation} 
W(m_2)-W(m_1) \ge \frac{1}{\lambda h} \binom{m_1-2}{h-2} (m_2-m_1), 
\quad \text{ if $m_2 - m_1 \ge 0$}.
\label{zenoW}
\end{equation}
Using this inequality with $m_2=m_+(n)$, $m_1=m_*(n)$ in \eqref{Same} we obtain
\[
\log\E N_{m_+(n)}\le - \frac{1}{\lambda h} m_+(n) 
\binom{m_*(n)-2}{h-2} (m_+(n)-m_*(n)) -\xi(n,{m_+(n)}).
\]
Using \eqref{m*theta} we see that 
$m_+(n) = \Theta\left((\log n)^{\frac{1}{h-1}}\right)$
and
$\binom{m_*(n)-2}{h-2} = \Theta((\log n)^{\frac{h-2}{h-1}})$.
We also have $m_+-m_*(n) \ge C_n/\log n$.
Hence
\[
\log \E N_{m_+(n)} \le -\Theta(C_n) + o(1)
\]
and this yields \eqref{41}.

To prove \eqref{42}, we use \eqref{zenoW} 
with $m_2=m_*(n)$, $m_1=m_-(n)$
and then \eqref{Same} and proceed analogously.
\end{proof}

\section{\bfseries\scshape Proof of the upper bound}
\label{upperboundsec}
We now prove \eqref{II} of Theorem \ref{thm2}.
This makes use of the first half of Theorem \ref{exp-phtr}.
We have
\[
\P(M_n \ge m_+(n)) = \P(N_{m_+(n)} \ge 1)  \le \E N_{m_+(n)}.
\]
But $\E N_{m_+(n)} \to 0$, by \eqref{41} and the fact that $C_n \to \infty$.
\qed


\section{\bfseries\scshape The lower bound: preparation} 
\label{seclb}
For the lower bound we use the second moment method, namely the inequality
\[
\P(N_m>0) \ge \frac{(\E N_m)^2}{\E N_m^2},
\]
from which a sufficient condition for \eqref{I} of Theorem \ref{thm2} is
$\liminf_{n \to \infty} \frac{(\E N_{m_-(n)})^2}{\E N_{m_-(n)}^2} \ge 1$
or
\begin{equation} 
\limsup_{n \to \infty} \frac{\E N_{m_-(n)}^2}{(\E N_{m_-(n)})^2}\le 1.
\label{limsupcond}
\end{equation}
The second moment $\E N_m^2$ cannot be computed exactly, but it can be estimated.
But first we rewrite the random variable $N_m$ in a convenient form.
Squaring expression \eqref{Nm} for $N_m$ gives
\begin{equation} 
N_m^2 = \sum_{f,g \in \MM_m} 
\bigg(\prod_{e\in D_f^{(h)}}  \1_{X_e=Y_{f(e)}} \bigg)
\bigg(\prod_{\tilde e\in D_g^{(h)}}  \1_{X_{\tilde e}=Y_{g(\tilde e)}} \bigg)
\label{ENm2}
\end{equation}
Define
\[
\VV(f,g):= D_f^{(h)} \cup D_g^{(h)} \cup R_f^{(h)} \cup R_g^{(h)},
\]
and, for each $e \in \VV(f,g)$, the random variables
\begin{equation} 
Z_e := \begin{cases}
X_e, & \text{ if } e \in D_f^{(h)} \cup D_g^{(h)} 
\\
Y_e, & \text{ if } e \in R_f^{(h)} \cup R_g^{(h)} 
\end{cases}.
\label{XYdef}
\end{equation}   
Define also, for each
\[
C \subset \VV(f,g), \text{ with } |C| \ge 2, 
\]
the random variable
\begin{equation} 
Z(C) := \1_{\{\text{$e\mapsto Z_e$ is constant on $C$}\}}.
\label{ZofC}
\end{equation}
For example, $Z(\{e, f(e), g(e)\}) 
= \1_{\{Z_e=Z_{f(e)} = Z_{g(e)}\}}
= \1_{\{X_e=Y_{f(e)} = Y_{g(e)}\}}$
Then set
\begin{equation} 
\EE_f := \big\{\{e,f(e)\}:\, e \in D_f^{(h)}\big\}, \quad
\EE_g := \big\{\{e,g(e)\}:\, e \in D_g^{(h)}\big\}.
\label{EEfgdef}
\end{equation}
The elements of $\EE_f \cup \EE_g$ are denoted by $\epsilon, \epsilon',\ldots$
Each $\epsilon \in \EE_f \cup \EE_g$ has $|\epsilon| \ge 2$ and 
$\epsilon \subset \VV(f,g)$. So $Z(\epsilon)$ is defined by \eqref{ZofC}.

Rewrite now \eqref{ENm2} as
\[
\begin{aligned}
N_m^2 
= \sum_{f,g \in \MM_m}
\prod_{\epsilon \in \EE_f} Z(\epsilon)
\prod_{\epsilon \in \EE_g} Z(\epsilon)
&= \sum_{f,g \in \MM_m}
\prod_{\epsilon \in \EE_f\setminus \EE_g} Z(\epsilon)
\prod_{\epsilon \in \EE_g\setminus \EE_f} Z(\epsilon)
\prod_{\epsilon \in \EE_f\cap\EE_g} Z(\epsilon)^2.
\end{aligned}
\]
Since $Z(\epsilon)^2=Z(\epsilon)$ the last display is written as
\[
N_m^2 = \sum_{f,g \in \MM_m} 
\prod_{\epsilon \in \EE_f \cup \EE_g} Z(\epsilon).
\]
Next observe that, for $\epsilon_1, \epsilon_2 \in \EE_f \cup \EE_g$,
\[
Z(\epsilon_1) Z(\epsilon_2) = Z(\epsilon_1 \cup \epsilon_2)
\text{ iff $\epsilon_1 \cap \epsilon_2 \neq \varnothing$.}
\]
More generally, we can express a condition that allows us to write
\begin{equation} 
Z(\epsilon_1) \cdots Z(\epsilon_r) = Z(\epsilon_1 \cup \cdots \cup \epsilon_r)
\label{chainr}
\end{equation}
if we define 
a relation $\sim$ on $\VV(f,g)$ by
\begin{equation} 
\parbox{0.775\linewidth}{
$e \sim e'$ if, by definition, $e = e'$ or there exists a finite sequence
$\epsilon_1, \ldots, \epsilon_\ell$ of elements of
$\EE_f \cup \EE_g$ such that
$e \in \epsilon_1$, $e' \in \epsilon_\ell$, and every two
adjacent sequence elements are intersecting:
$\epsilon_i \cap \epsilon_{i+1} \neq \varnothing$.
}
\label{simrel}
\end{equation}
Clearly, $\sim$ is an equivalence relation.
Then 
\[
\text{\eqref{chainr} holds iff for any
$e, e' \in \epsilon_1 \cup\cdots\cup \epsilon_r$ 
we have $e \sim e'$.}
\]

Now let 
\begin{equation} 
\text{$\CC(f,g)$ := set of equivalence classes of $\sim$.}
\label{CCdef}
\end{equation}
$\CC(f,g)$ forms a partition of $\VV(f,g)$.
So if we define, for each $C \in \CC(f,g)$, 
\[
\EE(C) := \{ \epsilon \in \EE_f \cup \EE_g:\, \epsilon \subset C\}
\]
then $\EE(C)$, where $C$ ranges in $\CC(f,g)$, forms a partition of
$\EE_f \cup \EE_g$.
Hence
\[
\prod_{\epsilon \in \EE_f \cup \EE_g} Z(\epsilon)
= \prod_{C \in \CC(f,g)} 
\prod_{\substack{\epsilon \in \EE_f\cup\EE_g \\ \epsilon \subset C}} Z(\epsilon)
= \prod_{C \in \CC(f,g)} Z(C)
\]
because, by \eqref{chainr},
$C \in \CC(f,g)$ iff for any $e,e' \in C$ we have $e \sim e'$.
Therefore,
\[
N_m^2 = \sum_{f,g \in \MM_m} \prod_{C \in \CC(f,g)} Z(C) 
\]
Moreover, 
for any two distinct (and hence disjoint) $C, C'$ equivalence classes, we have
that $Z(C)$ and $Z(C')$ are independent.  
Therefore,
\[
\E N_m^2 = \sum_{f,g \in \MM_m} \prod_{C \in \CC(f,g)} \E Z(C).
\]
Fix a $C \in \CC(f,g)$ and list its elements as
\[
C=\{e_1, \ldots, e_j; e_1', \ldots, e_k'\}
\]
such that the first $j$
of them are on $D_f^{(h)} \cup D_g^{(h)}$ and the rest $k$ in 
$R_f^{(h)} \cup R_g^{(h)}$.
Using the definition of $Z(C)$ and \eqref{XYdef} we write
\begin{align}
\E Z(C) &= \P(X_{e_1}=\cdots=X_{e_j} = Y_{e_1'} = \cdots = Y_{e_k'})
\nonumber
\\
&= (p^j q^k + \op^j \oq^k) =: \tau_{j,k}.
\label{EZofCandtaujk}
\end{align}
Finally, classify the equivalence classes according to the number
of elements they have in $D_f^{(h)} \cup D_g^{(h)}$ and 
$R_f^{(h)} \cup R_g^{(h)}$:
\begin{equation} 
\CC_{j,k}(f,g) = 
\left\{C \in \CC(f,g):\, |C \cap (D_f^{(h)} \cup D_g^{(h)})|=j,\, 
|C \cap (R_f^{(h)} \cup R_g^{(h)})|=k\right\},
\label{CCjkdef}
\end{equation}
to obtain
\begin{equation} 
\E N_m^2 = \sum_{f,g \in \MM_m} \prod_{j,k} 
\tau_{j,k}^{|\CC_{j,k}(f,g)|}.
\label{ENmsquared}
\end{equation}
We need to estimate the exponents in the last formula,
something that is done by introducing, for each pair $f,g$
of $m$-matchings a lifted graph
(a graph whose vertices are hyperedges) that we call dependency graph
and denote by $\gT(f,g)$; see \eqref{gTdef}.
On one occasion we will also need to introduce and ``unlifted'' graph
$\gt(f,g)$; see \eqref{gtdef} below.

\section{\bfseries\scshape The dependency graph} 
\label{depgraph}
Recall that an $m$-matching between $U$ and $V$ is a bijection
between two size-$m$ subsets, called $D_f$, $R_f$, of $U, V$, 
respectively.
Given an $m$-matching 
\[
D_f \xrightarrow{f} R_f
\]
we extend it, via \eqref{fext}, to 
\[
D_f^{(h)} \xrightarrow{f} R_f^{(h)},
\]
noticing that the extension is a $\binom{m}{h}$-matching,
that is, a bijection between $D_f^{(h)}$ and $R_f^{(h)}$.
Indeed, if $f(e)=f(e')$ then the sets $e$ and $e'$ are identical.

Now recall the set $\EE_f$, as defined in \eqref{EEfgdef}, whose elements are
$\{e,f(e)\}$, where $e$ ranges over $D_f^{(h)}$,
and consider the bipartite\footnote
{
\label{bipgr}
A bipartite graph with parts $V_1, V_2$ and edges $E$ with one endpoint in
$V_1$ and another in $V_2$ is denoted by $(V_1, V_2; E)$.
}
graph
$\gT_f := (D_f^{(h)}, R_f^{(h)}; \EE_f)$ 
whose set of edges is $\EE_f$ and
set of vertices the set $D_f^{(h)} \cup R_f^{(h)}$.
Do the same thing for another $m$-matching $g$ to obtain
the bipartite graph $\gT_g = (D_g^{(h)}, R_g^{(h)}; \EE_g)$
and then take their ``union'', that is, the bipartite graph
\begin{equation} 
\gT(f,g)=(\DD(f,g),\, \RR(f,g);\, \EE_f \cup \EE_g)
\label{gTdef}
\end{equation}
where
\[
\DD(f,g) :=D_f^{(h)} \cup D_g^{(h)}, \quad
\RR(f,g) :=R_f^{(h)} \cup R_g^{(h)},
\]
recalling that
\[
\VV(f,g) = D_f^{(h)} \cup D_g^{(h)} \cup R_f^{(h)} \cup R_g^{(h)}.
\]
We call $\gT(f,g)$ the \define{$(f,g)$-dependency graph}.
The equivalence relation \eqref{simrel} on $\VV(f,g)$ now satisfies
\begin{equation*} 
e \sim e' \iff \text{ there is a path between $e$ and $e'$ in $\gT(f,g)$}.
\end{equation*}
Moreover, the set $\CC(f,g)$ defined by \eqref{CCdef} has an
equivalent description:
\begin{equation} 
\CC(f,g) = \{\text{set of connected components of $\gT(f,g)$}\}.
\label{CCdef2}
\end{equation}

We next show that the elements of $\CC(f,g)$ are either paths
or cycles. 
Define the degree
\[
\Deg_{f,g}(e) := \text{ degree of $e$ in $\gT(f,g)$} \in \{1,2\}.
\]
The following is then obvious.
\begin{lemma}
\label{deglemma}
Any vertex $e$ of the dependency graph has degree $1$ or $2$.
More precisely, 
\[
\Deg_{f,g}(e) = \begin{cases}
1, & \text{ if $e$ belongs to $D_f^{(h)}$ or $D_g^{(h)}$ but not both}
\\
1, & \text{ if $e \in D_f^{(h)}\cap D_g^{(h)}$ and $f(e) = g(e)$}
\\ 
2, & \text{ if $e \in D_f^{(h)}\cap D_g^{(h)}$ but $f(e)\neq g(e)$}
\end{cases}
,
\]
and similarly for $e \in \RR(f,g)$.
\end{lemma}
The two degree-$1$ cases in Lemma~\ref{deglemma} are distinct: in the first,
$e$ is incident to exactly one of $\EE_f, \EE_g$; in the second, it is incident
to both, but the two edges coincide.
The following is a simple exercise in graph theory.
\begin{lemma}
Any graph whose vertices have degrees 1 or 2 only has connected components
that are either paths or cycles.
\end{lemma}
(Indeed, a connected graph with all degrees 2 is a cycle, and a connected graph
with all degrees 1 or 2 and at least one vertex of degree 1 is a path.)

Taking into account the last two lemmas and the fact that $\gT(f,g)$
is bipartite we can further easily show the following.
\begin{lemma} \label{ccut}
\begin{enumerate}
\item The set $\CC_{j,k}(f,g)$ is empty unless $|j-k| \le 1$.
\item If $C \in \CC_{j,k}(f,g)$ with $|k-j|=1$ then $C$ is a path.
\item If $C \in \CC_{j,j}(f,g)$ then $C$ is either a cycle or a path.
\end{enumerate}
\end{lemma}

Owing to (3) of Lemma \ref{ccut}, we write
\[
\CC_{j,j}(f,g) = \CC_{j, j}^o(f,g) \cup \CC_{j, j}^* (f,g), \text{ disjoint 
union,}
\]
where 
\[
\CC_{j, j}^o (f,g) := \{ C \in \CC_{j, j}(f,g) :\, 
\Deg_{f,g}(e) = 2 \text{ for all vertices $e$ of $C$}\}
\]
is a set of cycles
and
\[
\CC_{j, j}^* (f,g) := \CC_{j, j}(f,g) \setminus \CC_{j, j}^o (f,g).
\]
is a set of paths.
In particular the elements of $\CC_{1, 1}(f,g)$
are of the form $\{\{e,e'\}\}$ where $e' = f(e)$ or $e'=g(e)$
and are called trivial components.
Hence
\[
\CC_{1, 1}^o(f,g) 
= \varnothing, \qquad \CC_{1, 1}(f,g) = \CC^*_{1,1}(f,g).
\]

\begin{figure}[ht]
\centering
\begin{subfigure}{0.18\textwidth}
    \includegraphics[width=\linewidth]{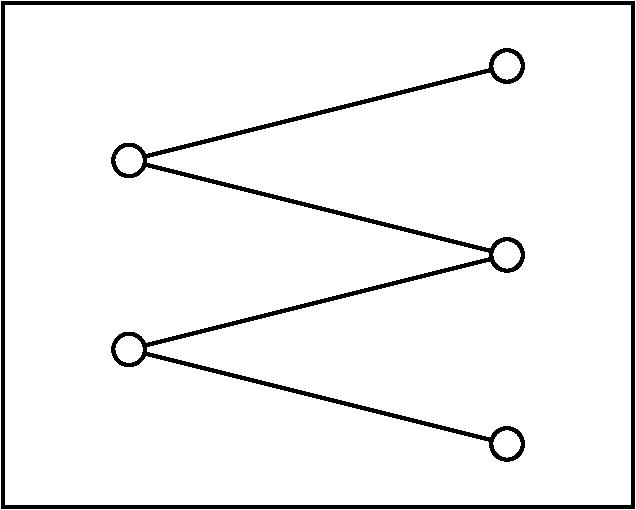}
\caption{an element of $\CC_{2,3}$}
\end{subfigure}
\begin{subfigure}{0.18\textwidth}
    \includegraphics[width=\linewidth]{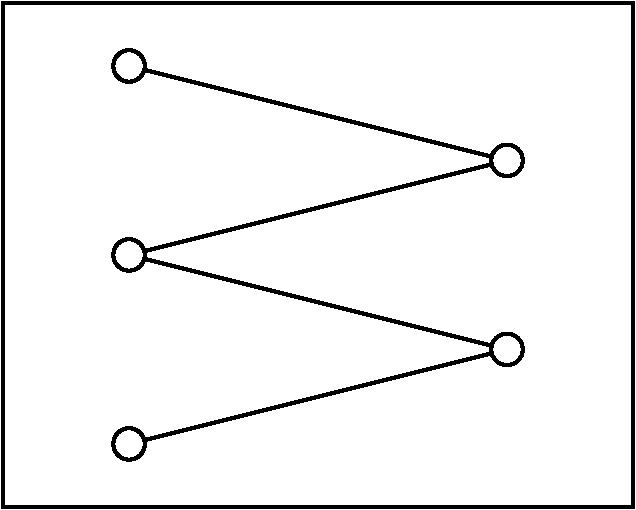}
\caption{an element of $\CC_{3,2}$}
\end{subfigure}
\begin{subfigure}{0.18\textwidth}
    \includegraphics[width=\linewidth]{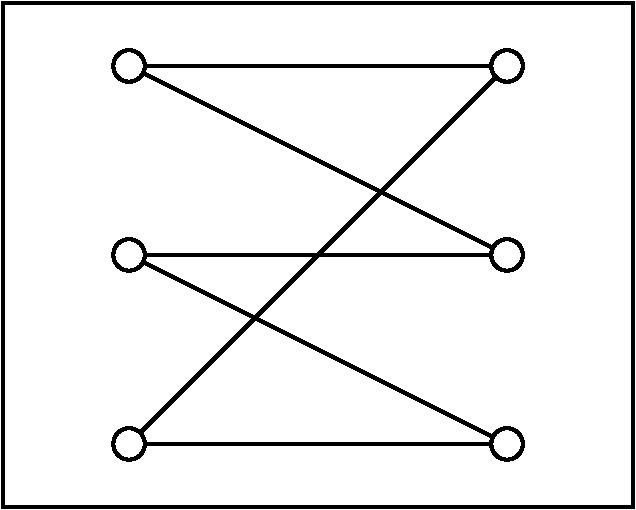}
\caption{an element of $\CC^o_{3,3}$}
\end{subfigure}
\begin{subfigure}{0.18\textwidth}
    \includegraphics[width=\linewidth]{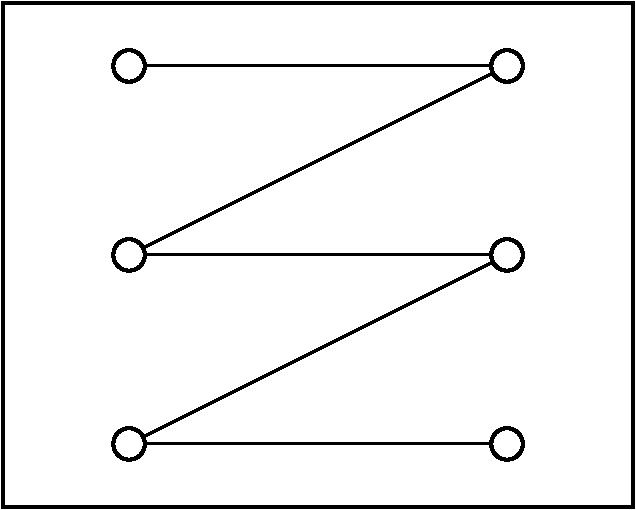}
\caption{an element of $\CC^*_{3,3}$}
\end{subfigure}
\begin{subfigure}{0.18\textwidth}
    \includegraphics[width=\linewidth]{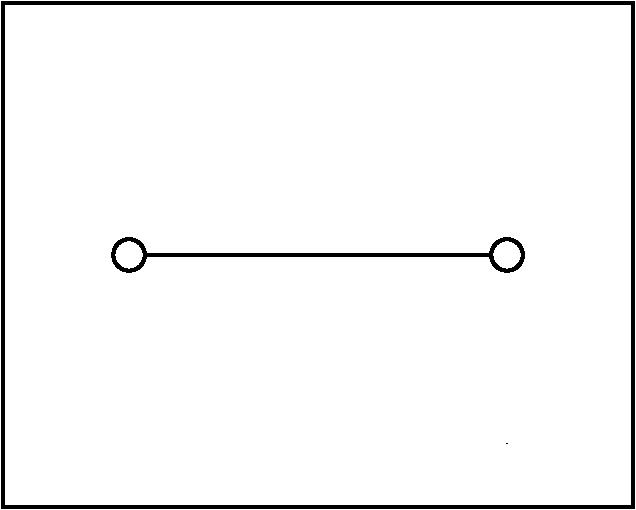}
\caption{an element of $\CC_{1,1}$}
\end{subfigure}
\caption{Circles represent vertices of $\gT(f,g)$,
each being a size-$h$ set.}
\label{figone}
\end{figure}

\begin{figure}[ht]
\centering
\begin{subfigure}{0.18\textwidth}
    \includegraphics[width=\linewidth]{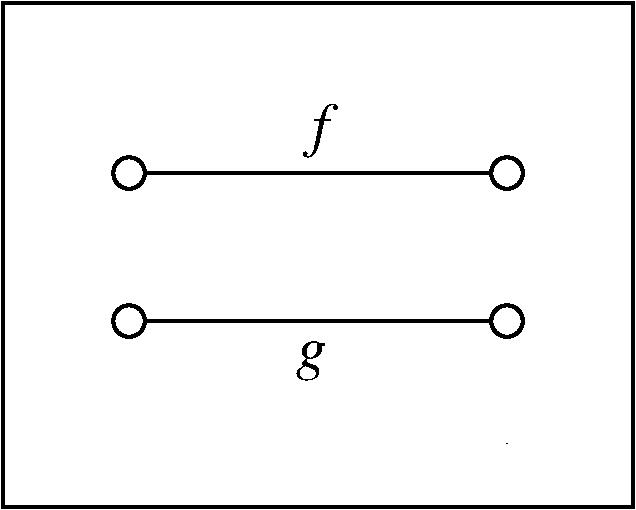}
\caption{two singlets}
\end{subfigure}
\hspace{0.01\textwidth}
\begin{subfigure}{0.18\textwidth}
    \includegraphics[width=\linewidth]{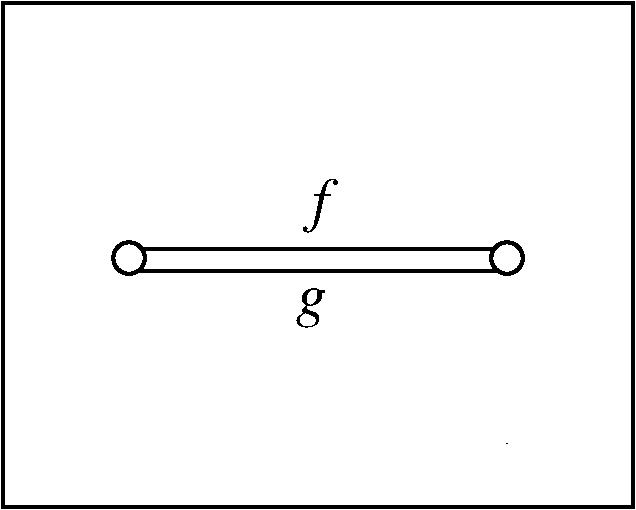}
\caption{one doublet}
\end{subfigure}
\caption{Further classifying trivial components,}
\label{figtwo}
\end{figure}

We classify trivial components further.
Consider a trivial connected component $\big\{\{e,e'\}\big\}$.
We have two mutually exclusive cases: 
(i) either $e'=f(e)$ but $e' \neq g(e)$ or vice versa; call
these components \define{singlets}.
(ii) $e'=f(e)=g(e)$; call these components \define{doublets}.
See Figure \ref{figtwo}.

\section{\bfseries\scshape Balance identities and
agreement points in the dependency graph}
\label{balidsec}

\subsection{\scshape Balance identities}      
Throughout this section, we fix two $m$-matchings $f$ and $g$. To simplify
notation, we write $\DD$ for $\DD(f,g)$ and similarly for the other symbols.

Recall that $\DD$ is the set of ``left'' vertices of the bipartite
graph \eqref{gTdef} and $\RR$ is the set of ``right'' vertices.
Owing to Lemma \ref{deglemma}, these vertices have degrees 1 or 2.
We use $\DD_j$ and $\RR_j$ to denote the sets of vertices in $\DD$ and $\RR$,
respectively, of degree $j$.
We count the sizes of these sets in two ways, directly and by counting
connected components, thus obtaining a number of balance identities.

Recall the definition \eqref{CCjkdef} of $\CC_{j,k}(f,g)$ and let
\[
c_{j,k}(f,g):=|\CC_{j,k}(f,g)|.
\]
By Lemma \ref{ccut}, we only have to deal with $c_{j,j+1}$, $c_{j+1,j}$
and $c_{j,j}$. The rest of the $c_{j,k}$ are zero.

\numero{1} 
A connected component with $j$ left vertices contributes $j$ to $\DD$. Since
there are $\sum_k c_{j,k}$ such components and the components are mutually
disjoint, we have 
\begin{equation} 
|\DD| = \sum_{j,k} j c_{j,k} 
= \sum ( j c_{j,j} + j c_{j,j+1} + (j+1) c_{j+1,j} ).
\label{DDone}
\end{equation}
The first sum is over $j,k \ge 1$ and the second over $j \ge 1$.
Similarly,
\begin{equation} 
|\RR| = \sum_{j,k} k c_{j,k} 
= \sum ( j c_{j,j} + (j+1) c_{j,j+1} + j c_{j+1,j} )
\label{RRone}
\end{equation}
Another way to count these cardinalities is by inclusion-exclusion:
\begin{equation} 
|\DD| = 2 \binom{m}{h} - \binom{d}{h}, \text{ where } 
d = |D_f^{(h)} \cap D_g^{(h)}|.
\label{DDalt}
\end{equation}
Similarly,
\begin{equation} 
|\RR| = 2 \binom{m}{h} - \binom{r}{h}, \text{ where } 
r = |R_f^{(h)} \cap R_g^{(h)}|.
\label{RRalt}
\end{equation}

\numero{2} 
Consider now vertices of degree 1.
The connected components that contribute to $\DD_1$ are those of $\CC_{j+1,j}$
and $\CC_{j,j}^*$, $j \ge 1$.
See Figure \ref{figone}.
Each component in $\CC_{j,j}^*$ contributes exactly 1 left vertex,
and each component in $\CC_{j+1,j}$ contributes 2 left vertices. So
\[
|\DD_1| = \sum (c_{j,j}^* + 2 c_{j+1,j}).
\]
Similarly,
\[
|\RR_1| = \sum (c_{j,j}^* + 2 c_{j,j+1}).
\]
We can count these cardinalities in a different way.

A left vertex has degree 1 in exactly two mutually exclusive cases:
(i) it is in exactly one of the sets $D_f^{(h)}$, $D_g^{(h)}$;
(ii) it is in their intersection and it is the left endpoint of a doublet.
Case (i) corresponds to the symmetric difference of the two sets, so
there are $2\binom{m}{h}-2\binom{d}{h}$ such vertices.
Case (ii) has the cardinality of the set
\begin{equation} 
\ZZ(f,g) := \left\{e \in D_f^{(h)} \cap D_g^{(h)}:\, f(e)=g(e)\right\},
\label{ZZdef}
\end{equation}              
that may be referred to as the set of {\bf agreement points} for $f$ and $g$
in the dependency graph.
We thus have
\[
|\DD_1| = 2 \binom{m}{h} - 2 \binom{d}{h} + |\ZZ|.
\] 
Similarly,
\[
|\RR_1| = 2 \binom{m}{h} - 2 \binom{r}{h} + |\ZZ|.
\]

\numero{3}
And now we count $\DD_2$ and $\RR_2$.
An element of $\CC_{j,j+1}$ contributes $j$ left vertices of degree 2.
An element of $\CC_{j+1,j}$ contributes $j-1$ left vertices of degree 2.
An element of $\CC^*_{j,j}$ contributes $j-1$ left vertices of degree 2.
An element of $\CC^o_{j,j}$ contributes $j$ left vertices of degree 2.
\[
|\DD_2| = \sum (j c_{j,j+1} + (j-1) c_{j+1,j}
+(j-1) c^*_{j,j} + j c^o_{j,j})
\]
Since $c_{j,j} = c^*_{j,j} + c^o_{j,j}$ we also have
\[ 
|\DD_2| = \sum (j c_{j,j+1} + (j-1) c_{j+1,j}
+(j-1) c_{j,j} +  c^o_{j,j}).
\]
Alternatively, since every vertex of $\DD$ has degree $1$ or $2$ by
Lemma~\ref{deglemma}, we have
\[
|\DD_2| = |\DD| - |\DD_1| = \binom{d}{h} - |\ZZ|.
\]
Similarly,
\begin{align}
|\RR_2| = \sum ((j-1) c_{j,j+1} + j c_{j+1,j}
+(j-1) c^*_{j,j} + j c^o_{j,j})
\nonumber
\\
= \sum ((j-1) c_{j,j+1} + j c_{j+1,j} + (j-1) c_{j,j} + c^o_{j,j}).
\label{RR2onebis}
\end{align}
From this we get
\begin{equation} 
|\RR_2| \ge \sum_{j \ge 2} j c_{j,j}^o 
\ge 2 \sum c^o_{j,j}.
\label{notice!}
\end{equation}
Alternatively,
\begin{equation} 
|\RR_2| = |\RR| - |\RR_1| = \binom{r}{h} - |\ZZ|.
\label{RR2alt}
\end{equation}

\subsection{\scshape Agreement points}      
Recall that the agreement points of $f$ and $g$ in the dependency graph
$\gT(f,g)$ is the set $\ZZ(f,g)$ defined in \eqref{ZZdef}.
The dependency graph 
\[
\gT(f,g)=( D_f^{(h)} \cup D_g^{(h)} ,\, R_f^{(h)} \cup R_g^{(h)} ;\, 
\EE_f \cup \EE_g)
\]                                                                              
is, in a very good sense, the lifted version of the graph
\begin{equation} 
\gt(f,g)=(D_f \cup D_g,\, R_f \cup R_g;\, E_f \cup E_g).
\label{gtdef}
\end{equation}
where
\[
E_f := \big\{\{u,f(u)\}:\, u \in D_f\big\}, \quad
E_g := \big\{\{u,g(u)\}:\, u \in D_g\big\}.
\]   
The agreement points of $f$ and $g$ in the graph $\gt(f,g)$ are
\begin{equation} 
Z(f,g) = \{u \in D_f \cap D_g:\, f(u)=g(u)\}.
\label{Zdef}
\end{equation} 

The sizes of the two sets of agreement points are related in the following lemma.
\begin{lemma}
\label{ZZlemma}
Let $f,g$ be two $m$-matchings between $U$ and $V$ and let
$\ZZ=\ZZ(f,g)$, $Z=Z(f,g)$ be the set of their agreement points 
for the graphs $\gT(f,g)$, $\gt(f,g)$, respectively.
\begin{equation*} 
|\ZZ| \le \binom{|Z|}{h} + \frac{d - |Z|}{2} \sum_{k=0}^{h-2} |Z|^{h-2-k}
\left( \frac{d - |Z|}{2}\right)^{\frac{k}{2}},
\quad \text{ where $d=|D_f^{(h)} \cap D_g^{(h)}|$.}
\end{equation*}
\end{lemma}

\begin{proof}
Consider
\[
\tau := f^{-1} \circ g
\]
\[
\text{
with domain $A:=g^{-1}(R_f \cap R_g)$ and range $B:=f^{-1}(R_f \cap R_g)$.}
\]
Since $g$ is a bijection from $A$ onto $R_f \cap R_g$ and $f^{-1}$
a bijection from $R_f \cap R_g$ onto $B$, it follows that
$\tau$ is a bijection from $A$ onto $B$.
Let $Z=\{u \in D_f \cap D_g:\, f(u)=g(u)\}$ be the agreement points of $f$ and 
$g$. Then 
\[
Z \subset A \cap B.
\]
We have $\tau(u)=u$ for all $u \in Z$, so
$\tau$ is the identity on $Z$.

Define
\[
\SS := \{S \subset A \cap B:\, \tau(S)=S\}.
\]
Note that $\SS$ is closed under unions. Define
\[
S_{max} := \bigcup_{S \in \SS} S
\]
so that $S_{max} \in \SS$.
In other words, $\tau$ is a permutation on $S_{max}$.
Clearly, 
\[
Z \subset S_{max},
\]
so we can write
\[
S_{max} = Z + (S_{max}-Z).
\]
The points of $Z$ are fixed points (1-cycles) for $\tau$
and $\tau$ has no fixed points outside $Z$. So 
$S_{max}-Z$ is split into nontrivial cycles of $\tau$ (if any).

Recall the definition of $\ZZ$ and notice that, due to
$D_f^{(h)} \cap D_g^{(h)} = (D_f \cap D_g)^{(h)}$,
\[
\ZZ = \{e\in (D_f \cap D_g)^{(h)}:\, f(e)=g(e)\}.
\]
We claim that
\[
\ZZ = \{e \subset S_{max}:\, |e|=h,\, \tau(e)=e\} =: \tilde\ZZ.
\]
To see that $\ZZ \subset \tilde \ZZ$, let $e \in \ZZ$. 
Then $e \subset D_f\cap D_g$, $|e|=h$ and $f(e)=g(e)$.
Hence $f^{-1}(g(e))=e$, i.e., $\tau(e)=e$.

{To see that $e \subset S_{max}$, let $x \in e$,
$g(x)\in g(e)=f(e) \subset R_f$, so $g(x) \in R_f \cap R_g$, hence
$x \in A$. Similarly, $x \in B$. So $e \subset A \cap B$ and since
$e\in \SS$ we have $e \subset S_{max}$.}

To see that $\tilde \ZZ \subset \ZZ$, let $e \subset S_{max}$
with $|e|=h$ and $\tau(e)=e$. Since $S_{max} \subset D_f \cap D_g$,
we have $e \subset D_f \cap D_g$.
Moreover, $e=\tau(e) = f^{-1}(g(e))$ and hence $f(e)=g(e)$.
Hence $e \in \ZZ$.
We have thus shown that $|\ZZ|$ equals the number of $\tau$-invariant
size-$h$ subsets of $S_{max}$, so we count these instead, using the fact
that $Z$ is the set of fixed points of $\tau$. Let $z = |Z|$ and recall
that $d=|D_f \cap D_g|$.
Let $e \subset S_{max}$ of size $|e|=h$, with $\tau(e)=e$, or,
equivalently, $f(e)=g(e)$, and write
\[
e = (e \cap Z) + (e \setminus Z) \equiv e_* + e_0.
\]
Since $\tau(x)=x$ for all $x \in e_*$, and $f=g$ on $e_* \subset Z$, the
condition $f(e)=g(e)$ is equivalent to $f(e_0)=g(e_0)$.
Classify according to $k=|e_0|$, which means $h-k=|e_*|$.

If $k=0$ then $|e_*|=h$ and so there are $\binom{z}{h}$ choices for $e_*$.

The case $k=1$ is impossible because nontrivial cycles have length at least 2.

Assume $k \ge 2$. There are $\binom{z}{h-k}$ ways to choose $e_*$.
Choose $e_0$ as a union of nontrivial cycles of total size $k$.
Each cycle has length at least 2, so the union uses at most
$\lfloor k/2 \rfloor$ cycles.
The total number of nontrivial cycles is at most
$\frac12(|S_{max}|-z) \le \frac12(d-z)$.
So the number of choices is  at most 
$ \lfloor \frac12(d-z) \rfloor^{\lfloor k/2 \rfloor}
\le (\frac{d-z}{2})^{k/2}$.
Therefore,
\[
\begin{aligned}
|\ZZ| &\le \binom{z}{h} + \sum_{k=2}^h \binom{z}{h-k} 
\lfloor \tfrac12(d-z) \rfloor^{\lfloor k/2 \rfloor}
\\
&\le \binom{z}{h} + \sum_{k=2}^h {z}^{h-k} \bigg(\frac{d-z}{2}\bigg)^{k/2}
\\
&= \binom{z}{h} + \frac{d-z}{2} \sum_{k=0}^{h-2} z^{h-2-k} 
\bigg(\frac{d-z}{2} \bigg)^{k/2}.
\end{aligned}
\]
\end{proof}

\section{\bfseries\scshape Sets of pairs of $m$-matchings}
\label{setsofpairs}
The work in the previous sections enables us to estimate the exponents
in \eqref{ENmsquared}.  It turns out that we further need to classify
the outer summation in \eqref{ENmsquared} according to appropriate sets
of pairs $(f,g)$.  We will later write
\begin{equation*} 
\E N_m^2 = \sum_{d=0}^m \sum_{r=0}^m \sum_{(f,g) \in \HH_{d,r}}\prod_{j,k} 
\tau_{j,k}^{|\CC_{j,k}(f,g)|},
\end{equation*}
where
\begin{equation} 
\HH_{d,r} :=\{(f,g) \in \MM_m \times \MM_m:\,
|D_f \cap D_g| = d,
|R_f \cap R_g| = r\},
\quad 0 \le d,r \le m,
\label{HHdrdef}
\end{equation}
and try to establish a bound for the last product that depends on $(f,g)$ only
through $d$ and $r$. This necessitates the counting of the size of $\HH_{d,r}$.

We will also need the finer class
\begin{equation} 
\HH_{d,r,\ell} := \{(f,g) \in \HH_{d,r}:\, |Z(f,g)|=\ell\}, \quad 
0 \le \ell \le d \wedge r,
\label{HHdrldef}
\end{equation} 
those pairs $(f,g)$ of $m$-matchings in $\HH_{d,r}$
with exactly $\ell$ agreement points in the graph $\gt(f,g)$.

\numero{1} {\bf Size of $\HH_{d,r}$}.
We claim that
\begin{equation} 
|\HH_{d,r}| = \hh(d) \hh(r) m!^2
\label{HHdrformula}
\end{equation}
where
\begin{equation} 
\hh(j)
= \binom{n}{m-j, m-j, j, n-2m+j} 
\label{hhdef}
\end{equation} 
The argument is as follows.
To select an $(f,g) \in \HH_{d,r}$, first select sets $F, G \subset
U$ and $F', G' \subset V$, all of size $m$, such that $|F \cap G|=d$
and $|F' \cap G'|=r$.  And then select a bijection $f: F\to F'$ and a
bijection $g: G \to G'$.
There are $\hh(d)$ ways to select $(F,G)$ 
and $\hh(r)$ ways to select $(F',G')$.
There are $m!$ bijections $f: F\to F'$
and $m!$ bijections $g: G\to G'$. The product of these four
integers is the size of $\HH_{d,r}$.

\numero{2} {\bf Size of $\HH_{d,r,\ell}$}.
We estimate first the size of
\[
\HH_{d,r, \ge \ell} := \bigcup_{k=\ell}^{d \wedge r} \HH_{d,r,k}.
\]                     
We claim that
\begin{equation} 
|\HH_{d,r, \ge \ell}|
\le 
|\HH_{d,r}| \binom{d}{\ell}
\binom{r}{\ell} \frac{\ell!}{(m)_\ell^2}.
\label{Hdrbiggerl}
\end{equation} 
To see this, we enumerate a particular set of constructions.
Each construction consists of four steps:
(i) selecting, as before, $F, G, F', G'$, 
with $|F\cap G|=d$ and $|F' \cap G'| = r$;
(ii) then selecting sets $Q \subset F \cap G$, $Q' \subset F' \cap G'$, 
with $|Q|=|Q'|=\ell$;
(iii) then selecting a particular bijection
\[
\phi: Q \to Q';
\]
(iv) and finally extending $\phi$ to $f$ 
and $\phi$ to $g$.
Since (i) can be done in $\hh(d) \hh(r)$ ways,
(ii) can be done in $\binom{d}{\ell} \binom{r}{\ell}$ ways,
(iii) can be done in $\ell!$ ways,
and (iv) can be done in $(m-\ell)!^2$  ways,
the number of such constructions is
\begin{equation} 
\begin{aligned}
K_\ell&:= \hh(d) \hh(r)
\binom{d}{\ell} \binom{r}{\ell} \ell! (m-\ell)!^2.
\\
&= |\HH_{d,r}| \binom{d}{\ell} \binom{r}{\ell} \frac{\ell!}{(m)_\ell^2}
\end{aligned}
\label{Kell1}
\end{equation}
Another way to compute $K_\ell$ is 
by counting triples $(f,g,Q)$ with $(f,g) \in \HH_{d,r, \ge \ell}$
and $Q \subset Z(f,g)$, $|Q|=\ell$. That is,
\begin{equation} 
K_\ell = \sum_{k=\ell}^{d\wedge r} |\HH_{d,r,k}|\, \binom{k}{\ell}.
\label{Kell2}
\end{equation}
Equating \eqref{Kell1} and \eqref{Kell2} gives
\[
\sum_{k=\ell}^{d\wedge r} |\HH_{d,r,k}|\, \binom{k}{\ell}
= |\HH_{d,r}| \binom{d}{\ell} \binom{r}{\ell} \frac{\ell!}{(m)_\ell^2}
\]
Since $\binom{k}{\ell} \ge 1$, the left term of the last display
is not less than $\sum_{k=\ell}^{d\wedge r} |\HH_{d,r,k}|$ which is precisely
equal to $|\HH_{d,r,\ge \ell}|$, and this proves the inequality
\eqref{Hdrbiggerl}.

We now derive an upper bound for $|\HH_{d,r,\ell}|$.
\begin{equation} 
|\HH_{d,r,\ell}| \le |\HH_{d,r}| \binom{d\wedge r}{\ell} \frac{1}{(m)_\ell}
\label{HHdrl}
\end{equation}
To see this, write
\[
|\HH_{d,r, \ell}| \le |\HH_{d,r,\ge \ell}| 
\le |\HH_{d,r}| \binom{d}{\ell} \binom{r}{\ell} \frac{\ell!}{(m)_\ell^2}
= |\HH_{d,r}| \binom{d\wedge r}{\ell}\binom{d\vee r}{\ell}\frac{\ell!}{(m)_\ell^2}
\le |\HH_{d,r}| \binom{d\wedge r}{\ell}\frac{1}{(m)_\ell},
\]
since $(d\vee r)_\ell = \binom{d\vee r}{\ell}\ell! \le (m)_\ell$ because $d\vee
r \le m$.

N.B. We can actually solve for $|\HH_{d,r,k}|$ by M\"obius inversion.
From \eqref{Kell2} we have
\[
|\HH_{d,r,k}| 
= \sum_{\ell=k}^{d \wedge r} (-1)^{\ell-k} \binom{\ell}{k} K_\ell.
\]
But $K_\ell$ is given by \eqref{Kell1} and involves $|\HH_{d,r}|$ which
has been computed explicitly.

\section{\bfseries\scshape The lower bound: synthesis and conclusion} 
\label{lowerboundfinale}
Define
\[
\B_m := \frac{\E N_{m}^2}{(\E N_{m})^2}.
\]
In \eqref{limsupcond} we noted that it suffices to show
\[
\limsup_{n \to \infty} \B_{m_-(n)} \le 1,
\]    
this being sufficient to prove \eqref{I} of Theorem \ref{thm2}.
Recalling that
$\tau = e^{-1/\lambda}$,
we rewrite \eqref{ENm} as 
\[
\E N_m = |\MM_m|\, \tau^{\binom{m}{h}}
\]
Setting
\begin{equation} 
\kappa(f,g) 
:= \frac{\prod_{j,k} \tau_{j,k}^{c_{j,k}(f,g)}}{\tau^{2\binom{m}{h}}}
\label{kappafg}
\end{equation}
we rewrite $\B_m$ as
\[
\B_m = \sum_{d,r} \frac{1}{|\MM_m|^2}
\sum_{(f,g)\in \HH_{d,r}} \kappa(f,g)
\]
where the summation is over $d$ and $r$ ranging in $\{0,1,\ldots,m\}$.
It is convenient to abbreviate the summand in $\B_m$ as
\begin{equation} 
\B_{d,r} := \frac{1}{|\MM_m|^2}
\sum_{(f,g)\in \HH_{d,r}} \kappa(f,g).
\label{Tdrterm}
\end{equation}
To show that $\limsup \B_m \le 1$ along $m=m_-(n)$, we will need
to further split the sum in $\B_m$ into the extreme terms and 
everything in between:
\begin{equation} 
\B_m = \sum_{d,r} \B_{d,r}
= \B_{0,0} + \sum\nolimits' \B_{d,r} + \B_{m,m} ,
\label{Bmsplit}
\end{equation}
where $\sum\nolimits'$ is a sum over all $d, r \in \{0,\ldots,m\}$
except $(d,r)=(0,0)$ and $(d,r)=(m,m)$.

\subsection{\scshape The lower extreme term}      
\begin{proposition}
Define $\B_{0,0}$ as in \eqref{Tdrterm}.
Under the assumptions of Theorem \ref{thm2}, but without \eqref{BA} and without 
$C_n \to \infty$, we have
\[
\B_{0,0} \to 1 \text{ as $n \to \infty$ along $m=m_-(n)$}.
\]
\end{proposition}

\begin{proof}
A pair $(f,g)$ of $m$-matchings is in $\HH_{0,0}$
iff $f$ and $g$ have disjoint domains and disjoint ranges.
We have
\[
|\HH_{0,0}| = \left(\frac{n!}{m!(n-2m)!}\right)^2.
\]
The dependency graph $\gT(f,g)$ in this case contains only
trivial connected components. Recalling the structure
of $\gT(f,g)$ from Section \ref{depgraph} and, in particular,
the structure of the classes $\CC_{j,k}(f,g)$ from lemma
\ref{ccut} and the discussion following it, we have $c_{j,k}(f,g)=0$
unless $j=k=1$, in which case
\[
c_{1,1}(f,g) = 2\binom{m}{h}.
\]
Therefore, from \eqref{kappafg},
\[
\kappa(f,g) = \frac{\tau^{2\binom{m}{h}}}{\tau^{2\binom{m}{h}}}
= 1.
\]
This implies that
\begin{equation*}
\B_{0,0} 
= \frac{|\HH_{0,0}|}{|\MM_m|^2}
= \frac{\left(\frac{n!}{m!(n-2m)!}\right)^2}
{\binom{n}{m}^4 m!^2}
= \left(\frac{(n-m)_m}{(n)_m}\right)^2
=
\left(\prod_{j=0}^{m-1}\left(1-\frac{m}{n-j}\right)\right)^2.
\end{equation*}

Recall that $m_-(n) = \lfloor m_*(n) - C_n/\log n\rfloor$, where
$C_n/\log n \to 0$ and $m_*(n)=\Theta((\log n)^{1/(h-1)})$.
But then $m=m_-(n) = o(n)$, so
$\prod_{j=0}^{m-1}(1-\frac{m}{n-j}) = 1-\frac{m^2}{n} + o(\frac{m^2}{n})$
as $n \to \infty$. Since, in addition, $m^2/n \to 0$, this converges to $1$.
\end{proof}

\subsection{\scshape A non-asymptotic bound for $\kappa(f,g)$}      
\label{subkappa}
We define some auxiliary parameters.
\begin{align*}
\gamma_{j,k} &:= \lambda \log (\tau/\tau_{j,k})
= \frac{\log \tau_{j,k}}{\log\tau}-1
\\
\omega &:= \frac{\max\{pq, \op\oq\}}{pq + \op\oq} 
\\ 
\beta &:= \sqrt{\max\left\{\omega, \frac{\tau_{1, 2}\tau_{2, 1}}{\tau^3}\right\}}
\end{align*}
We remark that
\[
\gamma_{j,k} \ge 0, \quad \gamma_{1,2}, \gamma_{2,1} \le 1, \quad \omega \le \beta^2.
\]
The first follows from $\tau_{j,k} \le \tau$;
the second from $\tau_{1,2}, \tau_{2,1} \ge \tau^2$;
the third is from the definition.
The following simple inequalities will be used in sections
\ref{subsupper} and \ref{subsmiddle}.                                                   

\begin{lemma}\label{beta<1}
Under \eqref{BA}, $\beta<1$.
\end{lemma}
\begin{proof}
Clearly, $\omega < 1$.
Since $\tau_{1,2} < \tau^{3/2}$ and $\tau_{2,1} < \tau^{3/2}$ we have
${\tau_{1,2}\tau_{2,1}}/{\tau^3} < {\tau^{3/2}\tau^{3/2}}/{\tau^3} = 1$.
Therefore, $\beta = \sqrt{\max\{\omega, \tau_{1,2}\tau_{2,1}/\tau^3\}}<1$.
\end{proof}

\begin{lemma}\label{gamma>1/2}
Under \eqref{BA}, $\gamma_{1,2}>1/2$.
\end{lemma}
\begin{proof}
By \eqref{BA}, $\tau_{1,2}<\tau^{3/2}$, so $\log\tau_{1,2}<\frac32\log\tau$, hence
$\gamma_{1,2} = \frac{\log\tau_{1,2}}{\log\tau}-1 > \frac32-1 = \frac12$.
\end{proof}

The following non-asymptotic bound for $\kappa(f,g)$ will be useful in
the sequel.
\begin{lemma}
For any pair $f,g$ of $m$-matchings,
\begin{equation} 
\kappa(f,g) \le 
\left(\frac{1}{\tau}\right)^{(1-\gamma_{1,2})\binom{d}{h}+\gamma_{1,2}\binom{r}{h}}
\beta^{\binom{r}{h}-|\ZZ(f,g)|},
\label{kappabound}
\end{equation}         
and
\begin{equation} 
\kappa(f,g) \le 
\left(\frac{1}{\tau}\right)^{(1-\gamma_{2,1})\binom{r}{h}+\gamma_{2,1}\binom{d}{h}}
\beta^{\binom{d}{h}-|\ZZ(f,g)|},
\label{kappabounddual}
\end{equation}
where $d= |D_f^{(h)}\cap D_g^{(h)}|$ and $r= |R_f^{(h)}\cap R_g^{(h)}|$.
\end{lemma}

\begin{proof}
We write $c_{j,k}$ since $f$ and $g$ are fixed.
From \eqref{kappafg},
\[
\tau^{2\binom{m}{h}} \, \kappa(f,g)  
= \prod_{j,k} \tau_{j,k}^{c_{j,k}}
= \prod_{j < k} \tau_{j,k}^{c_{j,k}}
\prod_{j = k} \tau_{j,k}^{c_{j,k}}
\prod_{k<j} \tau_{j,k}^{c_{j,k}}.
\]
Using $pq, \op\oq \le \omega \tau$, we now have
\begin{align*}
\tau_{j,k} & = p^jq^k+\op^j\oq^k
\\
& = (pq)^{j-1} \cdot p q^{k-j+1}
+ (\op\oq)^{j-1} \cdot \op \oq^{k-j+1}
\\
& \le (\omega \tau)^{j-1} \tau_{1,k-j+1}, \quad \text{ if } k\ge j.
\end{align*}
Similarly,
\[
\tau_{j,k} 
\le (\omega \tau)^{k-1} \tau_{j-k+1,1}, \quad \text{ if } j\ge k.
\]
Hence
\begin{align*}
\tau^{2\binom{m}{h}} \, \kappa(f,g) 
& \le \prod_{j < k} ((\omega \tau)^{j-1} \tau_{1,k-j+1})^{c_{j,k}}\,
\prod_j ((\omega\tau)^{j-1} \tau)^{c_{j,j}}\,
\prod_{k>j} ((\omega \tau)^{j-1} \tau_{k-j+1,1})^{c_{k,j}}
\\
&= \prod_j ((\omega \tau)^{j-1} \tau_{1,2})^{c_{j,j+1}}\,
\prod_j ((\omega\tau)^{j-1} \tau)^{c_{j,j}}\,
\prod_j ((\omega \tau)^{j-1} \tau_{2,1})^{c_{j+1,j}}
\\
&= \omega^\sA \tau^\sB \tau_{1,2}^{\sD_{1,2}} \tau_{2,1}^{\sD_{2,1}},
\end{align*}
where
\begin{align*}
\sA &= \sum_{j \ge 1} 
\big\{(j-1) c_{j,j+1} + (j-1) c_{j+1,j} + (j-1) c_{j,j} \big\}
\\
\sB &= \sum_{j \ge 1} 
\big\{(j-1) c_{j,j+1} + (j-1) c_{j+1,j} + j c_{j,j} \big\}
\\ 
\sD_{1,2} &= \sum_{j \ge 1} c_{j,j+1}, \quad
\sD_{2,1} = \sum_{j \ge 1} c_{j+1,j}.
\end{align*}
In what follows, we will use several of the balance identities from
Section \ref{balidsec}.
Using the balance identity
\[
\mathsf{B}+\mathsf{D}_{1,2}+2\mathsf{D}_{2,1}=|\DD|
\]
(which is \eqref{DDone}), we eliminate $\mathsf{B}$ and obtain
\[
\omega^\mathsf{A}
\tau^\mathsf{B}
\tau_{1,2}^{\mathsf{D}_{1,2}}
\tau_{2,1}^{\mathsf{D}_{2,1}}
= \omega^\mathsf{A} \tau^{|\DD|} 
\left(\frac{\tau_{1,2}}{\tau}\right)^{\mathsf{D}_{1,2}} 
\left(\frac{\tau_{2,1}}{\tau^2}\right)^{\mathsf{D}_{2,1}}.
\]
Since $\omega \le \beta^2$ and $\tau_{1,2}\tau_{2,1}/\tau^3 \le \beta^2$ (both
by the definition of $\beta$), we have
$\frac{\tau_{2,1}}{\tau^2} \le \frac{\beta^2\tau}{\tau_{1,2}}$.
Hence the previous display is at most
\[
\beta^{2\sA} \tau^{|\DD|} 
\left(\frac{\tau_{1,2}}{\tau}\right)^{\sD_{1,2}} 
\left(\frac{\beta^2\tau}{\tau_{1,2}}\right)^{\sD_{2,1}} 
= \beta^{2\sA+2\sD_{2,1}} \tau^{|\DD|}
\left(\frac{\tau_{1,2}}{\tau}\right)^{\sD_{1,2}-\sD_{2,1}}.
\]
We now look more closely at the three exponents of the right-hand side.
For the exponent of $\beta$ we have, using equation \eqref{RR2onebis},
inequality \eqref{notice!}, and equation \eqref{RR2alt},
\[
\sA + \sD_{2,1}
= \sum ( (j-1)c_{j+1,j} + (j-1)c_{j,j} + j c_{j,j+1}) = |\RR_2| -\sum c^o_{j,j}
\ge \frac12 |\RR_2|
= \frac12 \left[ \binom{r}{h} - |\ZZ|\right].
\]
For the exponent of $\tau$, use \eqref{DDalt}:
\[
|\DD| = 2\binom{m}{h}-\binom{d}{h}.
\]
For the last exponent, we have
\[
\sD_{1,2}-\sD_{2,1}  
= \sum c_{j,j+1} - \sum c_{j+1,j} 
= |\DD|-|\RR| = \binom{r}{h}-\binom{d}{h},
\]
where the middle equality follows by subtracting \eqref{RRone} from 
\eqref{DDone}, and the last by subtracting \eqref{RRalt} from
\eqref{DDalt}.
Using these observations, along with the fact that $\beta < 1$ under \eqref{BA}
(Lemma \ref{beta<1}), we have
\[
\tau^{2\binom{m}{h}} \, \kappa(f,g)  \le \beta^{\binom{r}{h}-|\ZZ|}\, \tau^{2\binom{m}{h}-\binom{d}{h}}\,
(\frac{\tau_{1,2}}{\tau})^{\binom{d}{h}-\binom{r}{h}}.
\]
Canceling terms we obtain
\begin{align*}
\kappa(f,g) 
& \le \beta^{\binom{r}{h} - |\ZZ|} 
\tau^{-\binom{d}{h}}
(\frac{\tau_{1,2}}{\tau})^{\binom{d}{h}-\binom{r}{h}}.
\end{align*}
Finally, from the definition of $\gamma_{1,2}$, we have
$\tau_{1,2} = \tau^{\gamma_{1,2}+1}$ and the last inequality is written 
exactly as \eqref{kappabound}.
Inequality \eqref{kappabounddual} follows by the same argument, using
$\mathsf{A}+\mathsf{D}_{1,2} \ge \frac12|\DD_2|$ and
$\mathsf{D}_{2,1}-\mathsf{D}_{1,2} = \binom{d}{h}-\binom{r}{h}$
in place of their counterparts.
\end{proof}

\subsection{\scshape The upper extreme term}      
\label{subsupper}
\begin{proposition}                                                     
\label{Tmm}
Define $\B_{m,m}$ as in \eqref{Tdrterm}.       
Under all the assumptions of Theorem \ref{thm2},
\[
\B_{m,m} \to 0 \text{ as $n \to \infty$ along $m=m_-(n)$}.
\]
\end{proposition}

First, let us clarify a concept.
\begin{definition}[uniform asymptotic equivalence]
Let $X_i(n)$, $Y_i(n)$ be two sequences 
indexed by $i$. We say that $X_i(n) \sim Y_i(n)$ 
uniformly in $i \in I(n)$ as $n \to \infty$ if 
$\lim_{n \to \infty} \sup_{i \in I(n)} \big|\frac{X_i(n)}{Y_i(n)}-1\big| = 0$.
\end{definition}
Finite products preserve this notion:
if $X_i'(n) \sim Y_i'(n)$ and $X_i''(n) \sim Y_i''(n)$  
uniformly in $i \in I(n)$, as $n \to \infty$,
then $X_i'(n) X_i''(n)  \sim Y_i'(n) Y_i''(n)$  
uniformly in $i \in I(n)$, as $n \to \infty$.

Second, we record an asymptotic fact needed below.

\begin{lemma}
\label{hdrlemma}
Let $m=m(n)$ be a sequence of integers
such that $m(n)=O(\log n)$ as $n \to \infty$. 
Let the class $\HH_{d,r}$ be defined by \eqref{HHdrdef}.
Then, as $n \to \infty$,
\begin{equation} 
\frac{|\HH_{d,r}|}{|\MM_m|^2} \sim \binom{m}{d} \binom{m}{r}
\frac{(m)_d(m)_r}{n^{d+r}},
\end{equation}
uniformly in $0 \le d,r \le m$.
\end{lemma}
\begin{proof}
To see this, recall that 
$|\HH_{d,r}| = \hh(d) \hh(r) m!^2$; see \eqref{HHdrformula}.
On the other hand, $|\MM_m|^2 = \binom{n}{m}^4 m!^2$; see \eqref{Mmsize}.
So
\[
\frac{|\HH_{d,r}|}{|\MM_m|^2} 
= \frac{\hh(d)}{\binom{n}{m}^2}
 \frac{\hh(r)}{\binom{n}{m}^2},
\]
so it suffices to show that
\[
\frac{\hh(d)}{\binom{n}{m}^2} \sim \binom{m}{d} \frac{(m)_d}{n^d}
\text{ uniformly in $0 \le d \le m$},
\]
and similarly for the second term.
Using \eqref{hhdef} we have
\[
\frac{\hh(d)}{\binom{n}{m}^2}
= \frac{(n-m)!^2}{n!(n-2m)!}\, \frac{(n-2m)!}{(n-2m+d)!}\,
\binom{m}{d}\, (m)_d.
\]
We now use the fact that $m$ is much smaller than $n$,
that is, $m=O(\log n)$, to easily get that
the first term on the right $\sim 1$ as $n \to \infty$,
and the second term $\sim 1/n^d$, uniformly in 
$0 \le d \le m$, as $n \to \infty$.
\end{proof}

\begin{corollary}
\label{hdrcoro}
Under the assumptions of Lemma~\ref{hdrlemma}, with $m=m_-(n)$, there is a
sequence $\chi(n)\to 1$, depending only on $n$, such that
\begin{equation} 
\frac{|\HH_{d,r}|}{|\MM_m|^2} \le \chi(n)\binom{m}{d}\binom{m}{r}\frac{(m)_d(m)_r}{n^{d+r}}
\quad \text{for all $n$ and all $0\le d,r\le m$.}
\end{equation}
\end{corollary}
\begin{proof}
Since $m_-(n)=\Theta((\log n)^{1/(h-1)})=O(\log n)$, Lemma~\ref{hdrlemma}
applies with $m=m_-(n)$.
\end{proof}

We next state an auxiliary lemma, purely about sequences, which will be used
in the proof of Proposition \ref{Tmm}.  
\begin{lemma}
\label{psilemma}
Let $h \ge 3$ and, for $m \ge \ell \ge 0$, define
\[
\bb(m,\ell) := \binom{m}{h}-\binom{\ell}{h}
- \sum_{k=0}^{h-2}\ell^{h-2-k}\left(\frac{m-\ell}{2}\right)^{\frac{k+2}{2}}.
\]
Let $0 < \beta < 1$. Then
\begin{equation} 
\psi(m) := \sum_{\ell=0}^m (m)_{m-\ell}\,\beta^{\bb(m,\ell)} \to 1
\text{ as } m \to \infty.
\label{psim}
\end{equation}
\end{lemma}

\begin{proof}
The term corresponding to $\ell=m$ in the sum
defining $\psi(m)$ equals 1.
We then just need to show that each of the sequences
\[
\psi_1(m) = \sum_{\ell\le \lfloor m/2\rfloor} 
(m)_{m-\ell} \beta^{\bb(m,\ell)},
\quad
\psi_2(m) = \sum_{\lfloor m/2\rfloor < \ell \le m-1} 
(m)_{m-\ell} \beta^{\bb(m,\ell)}
\]
converges to $0$.
Write $\bb(m,\ell)$ as the difference of two positive terms,
\[
\bb(m,\ell) =  \bb_1(m,\ell)- \bb_2(m,\ell),
\]
where $\bb_1(m,\ell)=\binom{m}{h}-\binom{\ell}{h}$.
Suppose $\ell \le m/2$, 
Then $\bb_1(m,\ell) \ge \binom{m}{h}-\binom{\lfloor m/2\rfloor}{h}
\ge c_1 m^h$, for all large $m$.
We also easily see that $\bb_2(m,\ell) \le c_2 m^{h-1}$. Hence
$\bb(m,\ell) \ge c_1 m^h - c_2 m^{h-1} \ge \frac{c_1}{2}  m^h$, for all
large $m$.
Hence
\[
\psi_1(m) \le \sum_{\ell\le \lfloor m/2\rfloor} (m)_{m-\ell} \beta^{(c_1/2) m^h}
\le m^{m+1} \beta^{(c_1/2) m^h} \to 0.
\]
Writing $\nu=m-\ell$ and assuming $\ell > m/2$, we have 
\[
\psi_2(m) \le \sum_{\nu=1}^\infty (m)_\nu \beta^{\bb(m,m-\nu)},
\]
and it remains to bound $\bb(m,m-\nu)$ from below.
Since $g(x) = \binom{x}{h}$ is convex on $x \ge h$, and since
$g'(x) \ge \frac{1}{h}\binom{x}{h-1}$ (as follows from the first equality in
\eqref{derivFF} by taking the $j=h-1$ term), we have
\[
\bb_1(m,m-\nu) = g(m) - g(m-\nu) \ge \nu g'(m-\nu)
\ge \frac{\nu}{h} \binom{m-\nu}{h-1} \ge c_1 \nu m^{h-1},
\]
for all large $m$, where $c_1>0$; the last inequality uses
$m-\nu \ge m/2$, which gives
$\binom{m-\nu}{h-1} \ge \binom{m/2}{h-1} \sim \frac{m^{h-1}}{2^{h-1}(h-1)!}$.
Also,
\[
\bb_2(m,m-\nu) = \sum_{k=0}^{h-2} (m-\nu)^{h-2-k}
\left(\frac{\nu}{2}\right)^{\frac{k+2}{2}}
\le c_2 (\nu+1) m^{h-2} \le 2 c_2 \nu m^{h-2},
\]
for all large $m$, where $c_2>0$.
Hence
\[
\bb(m,m-\nu) 
\ge \tfrac12 c_1 \nu m^{h-1}.
\]
With this lower bound, $\psi_2(m)$ is upper-bounded by
a geometric series:
\[
\psi_2(m) \le 
\sum_{\nu=1}^\infty m^\nu \beta^{\frac12 c_1 \nu m^{h-1}}
= m \beta^{\frac12 c_1  m^{h-1}}(1-m \beta^{\frac12 c_1  m^{h-1}})^{-1}
\to 0.
\]
\end{proof}

\begin{proof}[\bf\em Proof of Proposition \ref{Tmm}]
We let
\[
\B_{m,m,\ell}
= \frac{1}{|\MM_m|^2} \sum_{(f,g)\in \HH_{m,m,\ell}}\kappa(f,g),
\]
so that
\[
\B_{m,m} = \sum_{\ell=0}^m \B_{m,m,\ell}.
\]
Fix $(f,g) \in \HH_{m,m,\ell}$, that is, $f,g \in \HH_{m,m}$ with $\ell$
agreement points, as in \eqref{HHdrldef}.
Set $d=r=m$ in the non-asymptotic bound \eqref{kappabound} for $\kappa(f,g)$ 
to obtain
\[
\kappa(f,g) \le 
\left(\frac{1}{\tau}\right)^{\binom{m}{h}}
\beta^{\binom{m}{h}-|\ZZ(f,g)|}.
\]
We now upper-bound $|\ZZ(f,g)|$ using Lemma \ref{ZZlemma} to obtain
\[
\binom{m}{h}-|\ZZ(f,g)|
\ge \binom{m}{h}-\binom{\ell}{h} 
- \sum_{k=0}^{h-2} \ell^{h-2-k} \left(\frac{m-\ell}{2}\right)^{\frac{k+2}{2}}
= \bb(m,\ell).
\]
Hence, using also the non-asymptotic bound \eqref{HHdrl} 
for the size of $\HH_{m,m,\ell}$,
\[
\B_{m,m,\ell} 
\le \frac{|\HH_{m,m,\ell}|}{|\MM_m|^2}\,
\left(\frac{1}{\tau}\right)^{\binom{m}{h}} \beta^{\bb(m,\ell)}
\le \frac{|\HH_{m,m}|}{|\MM_m|^2}\, \frac{1}{\ell!}\,
\left(\frac{1}{\tau}\right)^{\binom{m}{h}} \beta^{\bb(m,\ell)}
\]
Setting $d=r=m$ in the last display and using Corollary \ref{hdrcoro}
we obtain
\[
\B_{m,m,\ell} \le
\chi(n) \, \frac{m!^2}{n^{2m}}\,\frac{1}{\ell!}\,
\left(\frac{1}{\tau}\right)^{\binom{m}{h}}\,
\beta^{\bb(m,\ell)},
\]
and so
\begin{equation} 
\B_{m,m} = \sum_{\ell=0}^m \B_{m,m,\ell}
\le \chi(n) \frac{m!}{n^{2m}} \, \left(\frac{1}{\tau}\right)^{\binom{m}{h}}\,
\sum_{\ell=0}^m (m)_{m-\ell}\, \beta^{\bb(m,\ell)}.
\label{andsot}
\end{equation}

Define $\psi$ as in \eqref{psim}
and write \eqref{andsot} as
\[
\B_{m,m}  \le \chi(n) \psi(m) \frac{m!}{n^{2m}} 
\left(\frac{1}{\tau}\right)^{\binom{m}{h}}.
\]
By Lemma \ref{beta<1} we have $\beta<1$. 
Hence Lemma \ref{psilemma} applies and gives
\[
\psi(m) \to 1 \text{ as $n \to \infty$ along $m=m_-(n)$.}
\]
Using Stirling's approximation,
$m! = m^m e^{-m} \sqrt{2\pi m} \, e^{\xi_1(m)}$,
where $\xi_1(m) \to 0$, we have
\[
\B_{m,m}  \le \chi(n) \psi(m) e^{\xi_1(m)}\,
\frac{e^{-m}}{n^{2m}} \,
{e^{\frac{1}{\lambda}\binom{m}{h}}} m^m \sqrt{2\pi m},
\]
and so, with $\delta(n,m) = \log(\chi(n) \psi(m)) +\xi_1(m)$,
\[
\begin{aligned}
\log \B_{m,m} 
&\le \delta(n,m) 
- m (2\log n+1) 
+m \left(\frac{1}{\lambda m}\binom{m}{h}+\log m+\frac{\log{2\pi m}}{2m}\right)
\\ 
&= \delta(n,m)  - m(2\log n+1 - W(m)).
\end{aligned}
\]
\footnote{It is worth noting here that $-\log \B_{m,m}$ is of the same
order as $\log \E N_m$. See \eqref{SamePrev}-\eqref{Same}.}
Using \eqref{wehave} we have that there is an $\varepsilon>0$
such that, for all large $n$,
\[
2\log n+1 - W(m_-(n)) \ge \varepsilon \frac{C_n}{m_-(n)}.
\]
Therefore, using the fact that $\delta(n,m_-(n)) \to 0$,
\[
\log \B_{m_-(n),m_-(n)} \le \delta(n,m_-(n)) - \varepsilon C_n \to -\infty.
\]
\end{proof}

\subsection{\scshape The middle terms}
\label{subsmiddle}
We finally deal with $\sum\nolimits' \B_{d,r}$ which means
summation over all $0 \le d,r\le m$, except
$(d,r)=(0,0)$ and $(d,r)=(m,m)$.
\begin{proposition}                                                     \label{Tmiddle}
Define $\sum\nolimits' \B_{d,r}$ as in \eqref{Tdrterm}-\eqref{Bmsplit}.
Under all the assumptions of Theorem \ref{thm2},
\[
\sum\nolimits' \B_{d,r} \to 0 
\text{ as $n \to \infty$ along $m=m_-(n)$}.
\]
\end{proposition}
\begin{proof}
Since $0<\beta<1$ under \eqref{BA},
the non-asymptotic bound \eqref{kappabound} for $\kappa(f,g)$ implies
\[
\kappa(f,g) \le 
\left(\frac{1}{\tau}\right)^{(1-\gamma_{1,2})\binom{d}{h}+\gamma_{1,2}\binom{r}{h}},
\]
and this will suffice for our purposes. We have, with $m=m_-(n)$,
\[
\begin{aligned}
\B_{d,r} &= \frac{1}{|\MM_m|^2}
\sum_{(f,g)\in \HH_{d,r}} \kappa(f,g)
\\
&\le \frac{|\HH_{d,r}|}{|\MM_m|^2}\,
e^{\frac{1-\gamma_{1,2}}{\lambda}\binom{d}{h}+\frac{\gamma_{1,2}}{\lambda}\binom{r}{h}}
\\
&\le \chi(n) \binom{{m}}{d} \binom{{m}}{r} \frac{({m})_d({m})_r}{n^{d+r}}\,
e^{\frac{1-\gamma_{1,2}}{\lambda}\binom{d}{h}+\frac{\gamma_{1,2}}{\lambda}\binom{r}{h}}
\\
&\le \chi(n) \frac{m^{4m}}{n^{d+r}}\,
e^{\frac{1-\gamma_{1,2}}{\lambda}\binom{d}{h}+\frac{\gamma_{1,2}}{\lambda}\binom{r}{h}}
\quad \text{for all $n$ and all $0 \le d, r \le m$}.
\end{aligned}
\]
We used Corollary \ref{hdrcoro} and the crude bounds $(m)_j, \binom{m}{j} \le m^m$.
Hence, with $m=m_-(n)$,
\[
\log \B_{d,r} \le \log \chi(n) + 4m \log m -(d+r) \log n
+ \frac{1-\gamma_{1,2}}{\lambda}\binom{d}{h}+\frac{\gamma_{1,2}}{\lambda}\binom{r}{h}
\quad \text{for all $n$ and all $0 \le d, r \le m$}.
\]
Using \eqref{wehave} of Section \ref{secappA}
in the weaker form
\[
2 \log n +1 - W(m_-(n)) \ge 0 \text{ for all large $n$},
\]
we obtain that
\[
\begin{aligned}
(d+r) \log n &\ge \frac{d+r}{2} W(m) - \frac{d+r}{2}
\\
&\ge \frac{d+r}{2} W(m) - m
\\
& \ge \frac{d+r}{2}\, \frac{1}{\lambda h!} (m-1)_{h-1} -m
\quad \text{for all large $n$ along } m=m_-(n),
\end{aligned}
\]
where, in the last inequality we used the definition \eqref{newW} of $W$.
Using this in the estimate for $\log \B_{d,r}$, we have that, with $m=m_-(n)$,
\[
\log \B_{d,r} \le \log \chi(n) + 4m \log m +m
-\frac{d+r}{2\lambda h!} (m-1)_{h-1}
+ \frac{1-\gamma_{1,2}}{\lambda}\binom{d}{h}+\frac{\gamma_{1,2}}{\lambda}\binom{r}{h}
\]
for all large $n$ along $m=m_-(n)$ and all $0 \le d, r \le m$.
We note that
\[
\log \chi(n) + 4m \log m +m \le 6 m \log m 
\quad \text{for all large $n$ along } m=m_-(n).
\]
Using $\binom{d}{h} = d\cdot (d-1)_{h-1}/h!$, and similarly for $r$,
we regroup terms to obtain, with $m=m_-(n)$,
\begin{multline*}
\log \B_{d,r} 
\le 6 m \log m
+ \frac{d}{\lambda h!}  \left[(1-\gamma_{1,2})(d-1)_{h-1} - \frac12(m-1)_{h-1}\right]
\\
+ \frac{r}{\lambda h!}  \left[\gamma_{1,2}(r-1)_{h-1} - \frac12(m-1)_{h-1}\right]
\quad \text{for all large $n$ and all $0 \le d, r \le m$}.
\quad \footnotemark
\end{multline*}
\footnotetext{Setting $d=r=0$ this gives $\log \B_{0,0} \le 6m \log m$,
and setting $d=r=m$ it gives $\log \B_{m,m} \le 6m \log m$,
In view of our results $\B_{0,0} \to 1$ and $\B_{m,m} \to 0$,
these bounds are true but useless. This is why we had to treat
the two extreme cases separately.}
We give names to the bracketed quantities:
\[
\begin{aligned}
\sQ_1 \equiv \sQ_1(d) 
&= (1-\gamma_{1,2})(d-1)_{h-1} - \frac12(m-1)_{h-1}
\\
\sQ_2 \equiv \sQ_2(r) 
&= \gamma_{1,2}(r-1)_{h-1} - \frac12(m-1)_{h-1}.
\end{aligned}
\]
So, with $m=m_-(n)$,
\begin{equation} 
\log \B_{d,r} 
\le 6 m \log m + \frac{1}{\lambda h!}(d\sQ_1+r\sQ_2)
\quad \text{for all large $n$ and all $0 \le d, r \le m$}.
\label{logbdr}
\end{equation}
To show that $\sum\nolimits' \B_{d,r} \to 0$ we will show that
$\sum\nolimits'_{r\le d} \B_{d,r} \to 0$ and
$\sum\nolimits'_{d\le r} \B_{d,r} \to 0$,
where, again, a prime on the sum means that the points
$(0,0)$ and $(m,m)$ are not included in the summation.
By the symmetric argument, it suffices to show the first.
By Lemma \ref{gamma>1/2} we have $1/2< \gamma_{1,2} \le 1$. 
So $\sQ_1 \le 0$ for all $d$, but $\sQ_2 \le 0$ only for small $r$.
We therefore define the critical point
\[
r_c \equiv r_c(m) = \min 
\left\{0\le r\le m:\, \gamma_{1,2} (r-1)_{h-1} - \tfrac{1}{2} (m-1)_{h-1} 
> 0\right\}.
\]
Then $\sQ_2 \le 0 \iff r < r_c$.
We examine the term $d \sQ_1 + r \sQ_2$ according as $r < r_c$ or $r \ge r_c$.

\numero{1} 
For $r < r_c$, 
\[
d \sQ_1 + r \sQ_2 \le d \sQ_1 \le \sQ_1 
\le - (\gamma_{1,2}-\tfrac12)(m-1)_{h-1}.
\]
This is a negative quantity and the inequality in \eqref{logbdr} becomes
\[
\log \B_{d,r} \le 6 m \log m - \frac{\gamma_{1,2}-\frac12}{\lambda h!} (m-1)_{h-1}. 
\]
Clearly then, there exists $c>0$ such that
\[
\log \B_{d,r} \le -c m^{h-1} \text{ for all large $n$},
\]
uniformly in $(d,r)$ with $r<r_c$ and $(d,r)\neq (0,0)$.
Therefore
\[
\sum_{\substack{r \le d,\ r < r_c \\ (d,r)\ne(0,0)}} \B_{d,r}
\le m^2 e^{-c\,m^{h-1}} \to 0.
\]

\numero{2} We now pass on to the $r \ge r_c$ case.
Since $\gamma_{1,2}\le 1$ and $h\ge 3$, we have
\[
\sQ_2(\lfloor m/2\rfloor)
= \gamma_{1,2}(\lfloor m/2\rfloor-1)_{h-1} - \tfrac12(m-1)_{h-1}
\le \left(\frac{1}{2^{h-1}}-\frac12\right)(m-1)_{h-1}(1+o(1)) < 0
\]
for all large $m$, hence 
\[
r_c > m/2 \text{ for all large } m.
\]
Since $\sQ_2 \ge 0$ for $r \ge r_c$ and since $r \le d$,
\[
\begin{aligned}
d\sQ_1 + r\sQ_2 & \le d(\sQ_1 + \sQ_2)
\\
&= d((1-\gamma_{1,2}) (d-1)_{h-1} + \gamma_{1,2} (r-1)_{h-1} - (m-1)_{h-1})
\end{aligned}
\]
Since $r\le d\le m$ and $(d,r)\ne(m,m)$, we have $r\le m-1$, hence
$(r-1)_{h-1}\le(m-2)_{h-1}$. Using also $d\le m$, we obtain
\[
\begin{aligned}
d\sQ_1 + r\sQ_2 
&\le d((1-\gamma_{1,2}) (m-1)_{h-1} + \gamma_{1,2} (m-2)_{h-1} - (m-1)_{h-1})
\\
&= -\gamma_{1,2} d ( (m-1)_{h-1} - (m-2)_{h-1} )
\\
&= -\gamma_{1,2} (h-1) d  (m-2)_{h-2}.
\end{aligned}
\]
Since $d \ge r \ge r_c > m/2$,
we further have
\[
d\sQ_1 + r\sQ_2 \le -\frac12 \gamma_{1,2} (h-1) m(m-2)_{h-2}.
\]
Hence
\[
\log \B_{d,r} \le 6 m \log m - \frac{\gamma_{1,2}}{2} m (m-2)_{h-2}.
\]
So there exists $c>0$ such that                                              
\[
\log \B_{d,r} \le -c m^{h-1} \text{ for all large $n$},
\]
and so
\[
\sum_{\substack{r_c \le r \le d \\ (d,r)\ne(m,m)}} \B_{d,r}
\le m^2 e^{-c\,m^{h-1}} \to 0.
\] 
\end{proof}

\mypara{On the restriction $h \ge 3$}
The restriction $h \ge 3$ enters only in the proof of
Proposition~\ref{Tmiddle}, in the estimate $\mathsf{Q}_2(\lfloor m/2\rfloor)<0$,
which uses $1/2^{h-1}<1/2$. The case $h=2$ with general $p,q$ is
treated in \cite{SWZ2025}.


\appendix
\addtocontents{toc}{\protect\setcounter{tocdepth}{1}} 

\section{\bfseries\scshape Properties 
of the threshold function and its inverse}
\label{secappA}
\numero{1} 
Recall that the threshold function $W$ is defined by
\begin{equation}
\label{Wagain}
W (x) = \frac{(x-1)_{h-1}}{\lambda h!} + \log x +
\frac{\log (2 \pi x)}{2x} , \quad x \ge h. 
\end{equation}
It is parametrized by a positive real number $\lambda$ and an integer $h \ge
2$.  We first observe that $W$ is positive and strictly increasing, being
the sum of two functions, the polynomial first term,
that is positive for $x \ge h$ and strictly increasing,
and the slowly-varying function
\[
f(x)=\log x + \frac{\log(2\pi x)}{2x},
\]
that is also positive. Moreover, $f(x)$ is  strictly increasing
on $x \ge 2$ because, as is easily seen, $f'(x) > 0$ if $x \ge 2$.

\numero{2}
For the purposes of this paper, we need a positive lower bound for the
derivative of $W$. We have, for all $x \ge h$,
\begin{equation} 
\label{newWprime}
W'(x)  = 
\frac{d}{dx} \left\{\frac{(x-1)_{h-1}}{\lambda h!}\right\} +f'(x)
\ge \frac{1}{\lambda h} \frac{(x-2)_{h-2}}{(h-2)!}
\ge \frac{1}{\lambda h}.
\end{equation}
For the first inequality, observe that, for $x \ge k$,
\begin{equation} 
\frac{d}{dx}[(x)_{k}]
= (x)_{k}\sum_{i=0}^{k-1}\frac{1}{x-i}
\ge (x)_{k}\frac{k}{x}
= k\,(x-1)_{k-1}.
\label{derivFF}
\end{equation}
Applying this with $k = h-1$ and $x$ replaced by $x-1$ gives
$\frac{d}{dx}[(x-1)_{h-1}] \ge (h-1)(x-2)_{h-2}$, hence the first inequality.
The second follows from $(x-2)_{h-2} \ge (h-2)!$ for $x \ge h$.

\numero{3} Since $W$ is continuous and strictly increasing on $[h,\infty)$
with $W(x) \to \infty$ as $x \to \infty$, it is
a bijection 
\[
[h,\infty) \xrightarrow{W} [W(h), \infty). 
\]
Hence $W^{-1}$ exists on $[W(h), \infty)$.
Therefore, the function $m_*(y)$, is uniquely defined by
\begin{equation} 
W (m_*(y)) = 2 \log y + 1,
\text{ for all $y \ge e^{(W(h)-1)/2}$. }
\label{uuu}
\end{equation}

\numero{4} Note that $m_*(y) \to \infty$ as $y\to\infty$. But,
as $x \to \infty$,
\[
W(x) = \frac{x^{h-1}}{\lambda h!}(1+o(1)).
\]
Hence, as $y \to \infty$,
\[
\frac{m_*(y)^{h-1}}{\lambda h!}(1+o(1)) = 2\log y +1,
\]
and so 
\begin{equation} 
\label{m*theta}
m_*(y) = (2\lambda h!)^{\frac{1}{h-1}} (\log y)^{\frac{1}{h-1}} (1+o(1))
 = \Theta((\log y)^{\frac{1}{h-1}}).
\end{equation}

\numero{5}
Recall that $m_-(n) = \lfloor m_*(n) - \frac{C_n}{\log n}\rfloor$,
where $C_n > 0$ and $C_n/\log n \to 0$.
We have
\begin{equation} 
\liminf_{n \to \infty}\frac{2\log n +1 - W(m_-(n))}{\frac{C_n}{m_-(n)}}>0.
\label{wehave}
\end{equation}
To see this, use the definition of $m_*$ from \eqref{uuu} and the 
mean value theorem to write the numerator as
\[
\begin{aligned}
2\log n +1 - W(m_-(n)) &= W(m_*(n))-W(m_-(n))
\\
&= W'(\xi_n)\, (m_*(n)-m_-(n)),
\end{aligned}
\]
for some $m_-(n) < \xi_n < m(n)$.
(Here we use the assumption that $C_n > 0$.)
Now use \eqref{newWprime} and $m_*(n)-m_-(n) \ge C_n/\log n$ to get
\[
2\log n +1 - W(m_-(n)) 
\ge 
\frac{1}{\lambda h} \frac{(\xi_n-2)_{h-2}}{(h-2)!} \, \frac{C_n}{\log n}.
\]
Hence
\[
\begin{aligned}
\frac{2\log n +1 - W(m_-(n))}{\frac{C_n}{m_-(n)}}
& \ge 
\frac{1}{\lambda h (h-2)!} \, \frac{ (m_-(n)-2)_{h-2} \, m_-(n)}{\log n}
\\
& = 
\frac{1}{\lambda h(h-2)!} \, \frac{(m_-(n)-2)_{h-2} \, m_-(n)}{m_*(n)^{h-1}}\,
\frac{m_*(n)^{h-1}}{\log n}.
\end{aligned}
\]
The middle term converges to $1$ because $m_-(n)/m_*(n)$ does so
(here we use the assumption that $C_n/\log n \to 0$)
and the $\liminf$ of the last fraction is strictly positive due to 
\eqref{m*theta}.
\\
N.B. Replacing $m_-(n)$ by $m_+(n)$ in \eqref{wehave}
reverses the inequality, but this is not needed in this paper:
\begin{equation*} 
\limsup_{n \to \infty}\frac{2\log n +1 - W(m_+(n))}{\frac{C_n}{m_+(n)}}<0.
\end{equation*}

\numero{6} Assume $h\ge 3$. A second-order
expansion of the threshold size gives
\begin{equation}
m_*(n)
= A(\log n)^{1/(h-1)}+\frac h2
+O\left(
\frac{\log\log n}{(\log n)^{1/(h-1)}}
\right),
\qquad
A=(2\lambda h!)^{1/(h-1)}.
\label{m*second}
\end{equation}

\begin{proof}
Since the roots of $(x-1)_{h-1}$ are
symmetric about $h/2$, we have
\[
(x-1)_{h-1}
=\left(x-\frac h2\right)^{h-1}
+O(x^{h-3}).
\]
Substituting
\[
x_n =A(\log n)^{1/(h-1)} + \frac{h}{2}
\]
into the definition \eqref{Wagain} of $W$, we obtain
\[
W(x_n) = 2 \log n +
O \left((\log n)^{(h-3)/(h-1)}
+ \log\log n \right).
\]
On the other hand, by \eqref{Wagain} and \eqref{m*theta},
\[
W'(x_n) = \Theta \left(
(\log n)^{(h-2)/(h-1)} \right)
\]
uniformly between $x_n$ and $m_*(n)$,
for all sufficiently large $n$.
Since $W (m_*(n)) = 2 \log n + 1$,
the mean value theorem yields
\[
\begin{aligned}
m_*(n) - x_n
& = O \left(\frac{1}{(\log n)^{1/(h-1)}}
+ \frac{\log\log n}{(\log n)^{(h-2)/(h-1)}}
\right) \\
& = O \left( \frac{\log\log n}{(\log n)^{1/(h-1)}} \right),
\end{aligned}
\]
where the last step uses $h\ge3$.
This proves (A.7).
\end{proof}

\section{\bfseries\scshape Index of notation and terminology}
\label{notationindex}

\subsection*{Symbols}

\begin{longtable}{p{0.18\linewidth} p{0.55\linewidth} p{0.20\linewidth}}
\hline
\textbf{Symbol} & \textbf{Meaning} & \textbf{Reference} \\
\hline
\endhead
$\PP(V)$ & power set of $V$ & Section~\ref{hypdefs} \\

$V^{(h)}$ & set of $h$-subsets of $V$, of size $\binom{|V|}{h}$ &
Section~\ref{hypdefs} \\

$\MM_m(V_1,V_2)$ & set of $m$-matchings between vertex sets $V_1$ and $V_2$ &
Definition~\ref{mmatch} \\

$D_f$, $R_f$ & domain and range of the $m$-matching $f$ &
Definition~\ref{mmatch} \\

$\II_m(\gG_1,\gG_2)$ & set of $m$-isomorphisms between hypergraphs $\gG_1$ and $\gG_2$ &
\eqref{Imdef} \\

$N_m$ & $|\II_m|$, the number of $m$-isomorphisms & Section~\ref{secub} \\

$M_n$ & size of the largest common induced subhypergraph & Theorem~\ref{thm2}
\\

$\HH_{d,r}$ & pairs $(f,g)\in\MM_m^2$ with $|D_f\cap D_g|=d$, $|R_f\cap
R_g|=r$ & \eqref{HHdrdef} \\

$\HH_{d,r,\ell}$ & pairs in $\HH_{d,r}$ with $|Z_{f,g}|=\ell$ &
\eqref{HHdrldef} \\

$Z_{f,g}$ & $\{u\in D_f\cap D_g : f(u)=g(u)\}$ (unlifted agreement points) &
\eqref{Zdef} \\

$\ZZ_{f,g}$ & $\{e\in D_f^{(h)}\cap D_g^{(h)} : f(e)=g(e)\}$ (lifted agreement
points) & \eqref{ZZdef} \\

$(A,B;E)$ & bipartite graph with parts $A$, $B$ and edge set $E$ &
Section~\ref{depgraph}, footnote \ref{bipgr} \\

$\gT(f,g)$ & dependency graph $(\DD_{f,g}, \RR_{f,g};\,\EE_{f,g})$ &
\eqref{gTdef} \\

$\gt(f,g)$ & unlifted dependency graph 
$(D_f \cup D_g,\, R_f \cup R_g;\, E_f \cup E_g)$ & \eqref{gtdef} \\

$\DD(f,g)$, $\RR(f,g)$ & left and right vertex sets of $\gT(f,g)$ &
Section~\ref{depgraph} \\

$\EE_f\cup \EE_g$ & edge set of $\gT(f,g)$ & \eqref{EEfgdef} \\

$\Deg_{f,g}$ & degree in $\gT(f,g)$ & Section~\ref{depgraph} \\

$\CC(f,g)$ & set of connected components of $\gT(f,g)$ & \eqref{CCdef}, \eqref{CCdef2}\\

$\CC_{j,k}(f,g)$ & components with $j$ left and $k$ right vertices &
\eqref{CCjkdef} \\

$\CC^o_{j,j}$, $\CC^*_{j,j}$ & cycle and path components in $\CC_{j,j}$ &
Section~\ref{depgraph} \\

$c_{j,k}(f,g)$ & $|\CC_{j,k}(f,g)|$ & Section~\ref{balidsec} \\



%
%
%

$W$ & threshold function & \eqref{newW} \\

$m_*$ & threshold size, defined by $W(m_*(y))=2\log y+1$ & \eqref{newm*} \\

$C_n$ & positive sequence with $C_n\to\infty$, $C_n/\log n\to0$ &
Theorem~\ref{thm2} \\

$m_\pm$ & $m_-(n)=\big\lfloor m_*(n)-\frac{C_n}{\log n} \big\rfloor$,
$m_+(n)=\big\lceil m_*(n)+\frac{C_n}{\log n} \big\rceil$ & \eqref{m+-} \\

$\kappa(f,g)$ & $\prod_{j,k}\tau_{j,k}^{c_{j,k}}/\tau^{2\binom{m}{h}}$ &
\eqref{kappafg} \\

$\B_m$ & $\E N_m^2/(\E N_m)^2$ & Section~\ref{lowerboundfinale} \\

$\B_{d,r}$ & $\frac{1}{|\MM_m|^2}\sum_{(f,g)\in\HH_{d,r}}\kappa(f,g)$ &
\eqref{Tdrterm} \\

$\mathsf{b}(m,\ell)$ & $\binom{m}{h}-\binom{\ell}{h} -
\sum_{k=0}^{h-2}\ell^{h-2-k}\left(\frac{m-\ell}{2}\right)^{(k+2)/2}$ &
Lemma \ref{psilemma} \\[1mm]
\hline
\end{longtable}

\subsection*{Positive constants}
\begin{longtable}{p{0.12\linewidth} p{0.35\linewidth} 
p{0.22\linewidth} p{0.20\linewidth}}
\hline
\textbf{Term} & \textbf{Meaning} & \textbf{Additional restrictions under \eqref{BA}} & \textbf{Reference} \\
\hline
\endhead
$\tau_{j,k}$ & $p^j q^k + \op^j\oq^k\le 1$ & &\eqref{EZofCandtaujk} 
\\                       
$\tau$ & $\tau_{1,1} = pq+\op\oq = e^{-1/\lambda}$ & & \eqref{newlambda} 
\\
$\lambda$ & $-1/\log\tau$ & $1/2\log2 < \lambda < \infty$ & \eqref{newlambda} 
\\
$\omega$ & $\max\{pq,\op\oq\}/\tau \in (1/2,1]$ & & Section~\ref{subkappa} 
\\
$\beta$ & 
$\sqrt{\max\{\omega, \tau_{1,2}\tau_{2,1}/\tau^3\}} \in (1/\sqrt{2}, \infty)$ & 
$\beta < 1$ & Section~\ref{subkappa} 
\\
$\gamma_{j,k}$ & $\lambda\log(\tau/\tau_{j,k})$ & & Section~\ref{subkappa} 
\\
& $0< \gamma_{1,2}, \gamma_{2,1} \le 1$
& & Section~\ref{subkappa} 
\\
\hline
\end{longtable}

\subsection*{Terminology}

\begin{longtable}{p{0.22\linewidth} p{0.52\linewidth} p{0.20\linewidth}}
\hline
\textbf{Term} & \textbf{Meaning} & \textbf{Reference} \\
\hline
\endhead
{\sc Bernoulli}$(U,p,h)$ & random $h$-hypergraph on vertex set $U$, each $h$-subset
an edge independently with probability $p$ & Section~\ref{probmodel} \\

$m$-matching & bijection between two $m$-subsets of $U$ and $V$ &
Definition~\ref{mmatch} \\
$m$-isomorphism & $m$-matching that is an isomorphism of induced
subhypergraphs & Definition~\ref{miso} \\
dependency graph & bipartite graph $\gT(f,g)$ encoding the forced equalities &
Section~\ref{depgraph} \\
trivial component & component of $\gT(f,g)$ with one left and one right vertex
& Section~\ref{depgraph} \\
doublet & trivial component with $f(e)=g(e)$ & Section~\ref{depgraph} \\
singlet & trivial component with $f(e)\ne g(e)$ & Section~\ref{depgraph} \\
balance identity & identity obtained by counting vertices of $\gT(f,g)$ in two
ways & Section~\ref{balidsec} \\
2-point concentration & concentration of an integer-valued random variable
on two consecutive values & Section~\ref{thresholdsec} \\
lifting & extension of $f:V_1\to V_2$ to $f:\PP(V_1)\to\PP(V_2)$ & \eqref{fext} \\
threshold function & the function $W$ & \eqref{newW} \\
threshold size & the function $m_*$, defined by $W(m_*(y))=2\log y+1$ & \eqref{newm*} \\
\hline
\end{longtable}



\begin{thebibliography}{99}


\bibitem{AchlioptasNaor2005}	
D.~Achlioptas and A.~Naor,
{The two possible values of the chromatic number of a random graph},
\emph{Ann. of Math. (2)} \textbf{162} (2005), no.~3, 1335--1351.


\bibitem{AlonKrivelevich1997}	
N.~Alon and M.~Krivelevich,
{The concentration of the chromatic number of random graphs},
\emph{Combinatorica} \textbf{17} (1997), no.~3, 303--313.

\bibitem{BenShimonKrivelevich2009}	
S.~Ben-Shimon and M.~Krivelevich,
{Random regular graphs of non-constant degree: concentration of the chromatic number},
\emph{Discrete Math.} \textbf{309} (2009), no.~12, 4149--4161.

\bibitem{BohmanHofstad2024}
T.~Bohman and J.~Hofstad,
{Two-point concentration of the independence number of the random graph},
\emph{Forum Math. Sigma} \textbf{12} (2024), e55.

\bibitem{ChD23}	
S.~Chatterjee and P.~Diaconis,
{Isomorphisms between random graphs},
\emph{J. Combin. Theory Ser.~B} \textbf{160} (2023), 144--162.

\bibitem{CFHH2021}	
D.~Chakraborti, A.~Frieze, S.~Haber, and M.~Hasabnis,
{Isomorphism for random $k$-uniform hypergraphs},
\emph{Inform. Process. Lett.} \textbf{166} (2021), 106039.

\bibitem{CAM97}	
P.~J. Cameron,
{The random graph},
in: \emph{The Mathematics of Paul Erdős II}
(R.~L. Graham and J.~Nešetřil, eds.),
{\em Algorithms and Combinatorics} \textbf{14}, 
Springer, Berlin, 1997, pp.~333--351.

\bibitem{CAM01}	
P.~J. Cameron,
{The random graph revisited},
in: \emph{European Congress of Mathematics} (C.~Casacuberta et al., eds.),
Progress in Mathematics \textbf{201}, Birkhäuser, Basel, 2001, pp.~267--274.


\bibitem{DF2011}	
A.~Dudek and A.~Frieze,
{Loose Hamilton cycles in random uniform hypergraphs},
\emph{Electron. J. Combin.} \textbf{18} (2011), no.~1, Paper 48.

\bibitem{DFG2015}	
M.~Dyer, A.~Frieze, and C.~Greenhill,
{On the chromatic number of a random hypergraph},
\emph{J. Combin. Theory Ser.~B} \textbf{113} (2015), 68--122.


\bibitem{ER63}	
P.~Erdős and A.~Rényi,
{Asymmetric graphs},
\emph{Acta Math. Acad. Sci. Hungar.} \textbf{14} (1963), no.~3--4, 295--315.

\bibitem{F1983}	
R.~Fagin,
{Degrees of acyclicity for hypergraphs and relational database schemes},
\emph{J. ACM} \textbf{30} (1983), no.~3, 514--550.

\bibitem{Feng2019}	
Y.~Feng, H.~You, Z.~Zhang, R.~Ji, and Y.~Gao,
{Hypergraph neural networks},
\emph{Proc. AAAI Conf. Artif. Intell.} \textbf{33} (2019), no.~1, 3558--3565.


\bibitem{GZCN09}	
G.~Ghoshal, V.~Zlatić, G.~Caldarelli, and M.~E.~J. Newman,
{Random hypergraphs and their applications},
\emph{Phys. Rev.~E} \textbf{79} (2009), no.~6, 066118.

\bibitem{GlebovLiebenauSzabo2015}	
R.~Glebov, A.~Liebenau, and T.~Szabó,
{On the concentration of the domination number of the random graph},
\emph{SIAM J. Discrete Math.} \textbf{29} (2015), no.~3, 1186--1206.

\bibitem{KL2002}	
M.~Karoński and T.~Łuczak,
{The phase transition in a random hypergraph},
\emph{J. Comput. Appl. Math.} \textbf{142} (2002), no.~1, 125--135.


\bibitem{L2024}	
T.~Lenoir,
{Isomorphisms between random $d$-hypergraphs},
arXiv:2405.04670 (2024).

\bibitem{M2013}	
D.~Marx,
{Tractable hypergraph properties for constraint satisfaction and conjunctive queries},
\emph{J. ACM} \textbf{60} (2013), no.~6, 42:1--42:51.

\bibitem{Matula1972}	
D.~W. Matula,
{Employee party problem},
\emph{Notices Amer. Math. Soc.} \textbf{19} (1972), A382--A382.

\bibitem{Muller2008}	
T.~M{\"u}ller,
{Two-point concentration in random geometric graphs},
\emph{Combinatorica} \textbf{28} (2008), no.~5, 529--545.

\bibitem{R64}	
R.~Rado,
{Universal graphs and universal functions},
\emph{Acta Arith.} \textbf{9} (1964), no.~4, 331--340.

\bibitem{SPS85}	
J.~Schmidt-Pruzan and E.~Shamir,
{Component structure in the evolution of random hypergraphs},
\emph{Combinatorica} \textbf{5} (1985), no.~1, 81--94.

\bibitem{SWZ2025}	
E.~Surya, L.~Warnke, and E.~Zhu,
{Isomorphisms between dense random graphs},
\emph{Combinatorica} \textbf{45} (2025), no.~4, Paper 35.



\bibitem{AI2021}
X.~Xia, H.~Yin, J.~Yu, Q.~Wang, L.~Cui, and X.~Zhang,
{Self-supervised hypergraph convolutional networks for session-based recommendation},
\emph{Proc. AAAI Conf. Artif. Intell.} \textbf{35} (2021), no.~5, 4503--4511.

\end{thebibliography}
\end{document}